\documentclass[12pt,oneside,reqno]{amsart}

\usepackage{comment}
\usepackage{mathtools,nccmath}
\usepackage{afterpage}
\usepackage{etoolbox}
\usepackage[english]{babel}
\usepackage{amssymb,amsmath,amsthm}
\usepackage{bbm}
\usepackage{fancyhdr}
\usepackage{enumerate}
\usepackage{ifthen}
\usepackage{color}
\provideboolean{shownotes} 
\setboolean{shownotes}{true}
\usepackage{hyperref}
\usepackage{graphicx}
\graphicspath{ {./images/} }

\newcommand{\margnote}[1]{
	\ifthenelse{\boolean{shownotes}}%
	{\marginpar{\raggedright\tiny\texttt{#1}}}%
	{}%
}

\newcommand{\hole}[1]{
	\ifthenelse{\boolean{shownotes}}%
	{\begin{center} \fbox{ \rule {.25cm}{0cm}
				\rule[-.1cm]{0cm}{.4cm} \parbox{.85\textwidth}{\begin{center}
						\texttt{#1}\end{center}} \rule {.25cm}{0cm}}\end{center}}
	{}
}
\theoremstyle{plain} \newtheorem{Theorem}{Theorem}
\theoremstyle{plain} 
\theoremstyle{plain} 
\theoremstyle{plain} 
\theoremstyle{definition} 
\theoremstyle{definition}
\theoremstyle{definition}
\theoremstyle{definition} 

\newcommand{\curl}{\mathop{\mathrm {curl}}}

\newcommand{\Rd}{{\mathbb{R}^d}}

\newcommand{\R}{{\mathbb{R}}}
\newcommand{\Zz}{{\mathbb{Z}}}

\newcommand{\dx}{\ \mathrm{d}x}
\newcommand{\dt}{\ \mathrm{dt}}
\newcommand{\eps}{\varepsilon}

\newcommand{\dv}{{\rm div \,}}
\newcommand{\T}{\mathbb{T}^d}

\newcommand{\vsp}[1]{\vspace{0.5cm}\par}

\DeclareMathOperator*{\esssup}{ess\,sup}

\numberwithin{equation}{section}
\numberwithin{Theorem}{section}
\numberwithin{Proposition}{section}
\numberwithin{Lemma}{section}
\numberwithin{Definition}{section}
\numberwithin{Remark}{section}

\newcommand{\ra}{\rangle}
\newcommand{\la}{\langle}

\newcommand{\fe}{F^\varepsilon}
\newcommand{\ve}{v^\varepsilon}

\newtheorem{definition}[Theorem]{Definition}
\allowdisplaybreaks

\usepackage{amssymb,amsmath,bm}
\usepackage{graphicx}
\usepackage{caption}
\usepackage{color}
\usepackage[usenames,dvipsnames]{xcolor}
\usepackage{tikz}
\newtheorem{proposition}{Proposition}[section]
\newtheorem{theorem}[proposition]{Theorem}

\newtheorem{lemma}[proposition]{Lemma}
\newtheorem{remark}[proposition]{Remark}
\newtheorem{example}[proposition]{Example}
\numberwithin{equation}{section}
\newcommand{\Nz}{{\mathbb N}}

\newcommand{\haz}{\widehat}

\renewcommand{\d}{{\rm d}}

\newcommand{\weak}{\rightharpoonup}

\newcommand{\cof}{\textrm{cof}\,}

\newcommand{\ove}{\overline}

\begin{document}

\setlength{\emergencystretch}{2em}

\title[Variational schemes for isothermal elastodynamics]{Isothermal elastodynamics beyond convexity: structure-preserving variational schemes for measure-valued solutions}

\author[K. Koumatos]{Konstantinos Koumatos}
\address[Konstantinos Koumatos]{\newline
Department of Mathematics
\newline
University of Sussex
\newline
Pevensey 2 Building
\newline
Falmer, Brighton, BN1 9QH, UK
}
\email{k.koumatos@sussex.ac.uk}

\author[A. Vikelis]{Andreas Vikelis}
\address[Andreas Vikelis]{\newline 
Department of Mathematics
Faculty of Mathematics
University of Vienna
Oskar-Morgenstern-Platz 1
1090 Vienna, Austria}
\email{andreas.panagiotis.vikelis@univie.ac.at}

\begin{abstract}
We develop a time-discrete variational scheme for the construction of dissipative measure-valued solutions to the equations of isothermal elastodynamics in the absence of any convexity assumption on the stored energy. The scheme relies on averaging the stress between successive deformation gradients so that its work agrees exactly with the change in stored energy. An application of Ekeland's variational principle allows us to compensate for the possible lack of minimisers at each time step, by providing approximate minimisers with an additional control on the residual in the corresponding Euler-Lagrange equations. We further show that the variational nature of the scheme imposes a restriction on the support of the generated Young measure. In particular, every deformation gradient in its support satisfies the Legendre--Hadamard condition. Finally, we establish a sharp estimate on the initial loss of mechanical energy and show that such a loss may occur even in the presence of a stationary classical solution.
\end{abstract}

\maketitle

\section{Introduction}\label{sec:int}

In this article, we consider the full dynamics of the system of isothermal hyperelasticity in the absence of external forces, namely

\begin{equation}
\partial_{tt}\, y(t,x) = \dv S(\nabla y(t,x)),\quad (t,x)\in Q_T:=(0,T)\times \Omega
\end{equation}
where $y:Q_T\to\R^d$ denotes the deformation of an elastic body with reference configuration $\Omega\subset\Rd$ and $S$ the Piola-Kirchhoff stress tensor. The above system of equations can be embedded in the class of systems of conservations laws by the change of variables
\begin{equation}
\label{eq:intro_cl}
    v:=\partial_t y,\qquad F:= \nabla y
\end{equation}
and takes the form
\begin{equation}
\partial_{t} v = \dv S(F),\quad \partial_t F = \nabla v.
\end{equation}
We note that the second equation imposes kinematic compatibility by propagating the condition $\curl F = 0$ from the initial data.

Under the assumption of hyperelasticity, the Piola-Kirchhoff stress tensor $S$ is given as the derivative of the stored-energy $W:\R^{d\times d}\to\R$, i.e.
\[
S(F) = DW(F).
\]
This assumption endows the system of hyperelasticity with a variational structure. Indeed, in statics, solutions of the equilibrium problem of hyperelasticity correspond to minimisers of the energy
\begin{equation}
\label{eq:intro_energy}
 \int_\Omega W(\nabla y)   
\end{equation}
under appropriate assumptions, allowing one to derive the Euler-Lagrange equations
\[
\dv DW(\nabla y) = 0.
\]
The theory of elasticity - static and dynamic - presents many mathematical difficulties due to the fact that frame-indifference rules out convexity of the stored-energy $W$. For this reason, weaker notions of convexity have been considered such as polyconvexity, quasiconvexity, and rank-one convexity. Rank-one convexity of $W$, which amounts to convexity of $W$ along rank-one directions in the space of matrices, is indeed the condition which makes the dynamic problem hyperbolic and the static one elliptic. However, rank-one convexity does not in general imply the existence of minimisers of \eqref{eq:intro_energy}. Instead, the latter is guaranteed by the stronger notion of quasiconvexity of $W$ in the sense of Morrey \cite{Morrey}, which reads
\begin{equation}
    \label{eq:intro_qc}
\int_\Omega \left[W(F+\nabla \varphi) - W(F)\right] \geq 0,
\end{equation}
for all matrices $F$ and test functions $\varphi\in W^{1,\infty}_0(\Omega,\Rd)$. This condition arises naturally as equivalent to the weak lower semicontinuity of \eqref{eq:intro_energy} but, its non-locality \cite{Jan}, makes the analysis of problems in elasticity very challenging. In the calculus of variations there is indeed a vast literature around quasiconvexity, while in dynamics the applications of this notion are far less understood. The first result can be found in \cite{KS19} and subsequently extended to more general $\mathcal{A}$-free settings in \cite{KV,GKV}. In these works, a G\aa rding-type inequality was proved for functions satisfying a strengthened version of ($\mathcal{A}$-)quasiconvexity which, combined with the relative entropy method \cite{Daf,DiPerna}, can recover stability and weak-strong uniqueness results. 

Regarding global existence for measure-valued solutions in elastodynamics, stable time-discrete or fully-discrete variational schemes which dissipate energy have been developed in the literature. All these works have been embedded in a convex-like setting, making their techniques rely heavily on convexity assumptions. For instance, the more tractable notion of polyconvexity, introduced by Ball in \cite{Ball_polyconvex}, has been considered which states that $W$ must be a convex function of the minors of its argument $F$, i.e. in dimension three,
\[
W(F) = g(F,\cof F, \det F)
\]
for some convex function $g$. For polyconvex elastodynamics, Qin \cite{Qin} observed that the system of equations \eqref{eq:intro_cl} can be embedded in a larger system in terms of the minors of $F$ which admits a convex energy. The crucial observation was that if the initial data lie in the manifold
\[
(F^0,Z^0,w^0) = (F^0, \rm{cof}\,F^0, \det F^0)
\]
then any solution remains in the same manifold for all times. This structure has been successfully exploited to construct measure-valued solutions via time-discrete schemes \cite{DST1,CGT2}, as well as for weak-strong uniqueness results \cite{DST2,CGT1} via the relative entropy method. 

In a similar vein, existence results have been established under the so-called Andrews-Ball condition which requires that the energy $W$ is semi-convex, i.e. that there exists a constant $\lambda>0$ making the function $W(F)+\lambda |F|^2$ convex. This property allows for an existence theory of weak solutions once linear viscosity is added to the equations of elasticity, see \cite{Andrews_Ball} for dimension one, \cite{Friesecke_Dolzmann} for arbitrary dimensions, and \cite{LKST} for the propagation of $H^1$ regularity in $F$ from the initial data and a uniqueness result in dimension two. This existence theory naturally results in measure-valued solutions for elasticity via vanishing viscosity limits \cite{Rie03,Prohl}. The condition of Andrews and Ball is indeed physically relevant for the description of microstructure as it allows for the loss of (rank-one) convexity within a compact. 

In the same spirit, approaches based on relaxation of non-convex energies have also been developed. For example, measure-valued solutions for the scalar problem of elasticity have been constructed in \cite{Dem_scalar} via time-discrete, variational schemes. There, the scalar nature of the problem makes the relaxed energy convex which then allows for discrete energy estimates to be obtained by controlling the sign of the relative (relaxed) energy
\begin{equation}
\label{eq:intro_relative}
 W(A|F):= W(A) - W(F) - DW(F):(A-F). 
\end{equation}
However, in the vectorial setting, relaxation amounts to taking the quasiconvex envelope of the energy and convexity, together with the control of the sign of \eqref{eq:intro_relative}, is lost. Hence, discrete energy estimates are no longer available. In this setting, \cite{CR04} generalised the results in \cite{Dem_scalar} under the additional structural assumption that the quasiconvex envelope of the energy is convex. 

In the present work, we develop time-discrete variational schemes producing measure-valued solutions to the equations of elasticity where the discrete energy estimates do not rely on the control of \eqref{eq:intro_relative}. Hence, no convexity assumption is required. Instead, we overcome this difficulty by asking that the work of the stress agrees exactly with the change in stored
energy. Indeed, writing $F_s=A+s(F-A)$, the fundamental theorem of calculus gives
\[
 W(F)-W(A) =\left(\int_0^1 DW(F_s)\,\d s\right):(F-A).
\]
Thus, the work of the averaged stress
\[
\Sigma_{\rm{av}}:= \int_0^1 DW(F_s)\,\d s
\]
equals the LHS of the above equation exactly regardless of the sign of the relative energy $W(A|F)$. This approach is reminiscent of the so-called Average Vector Field (AVF) methods \cite{Quispel_McLaren} which approximate a vector field by its average along the segment joining two successive states, in our context $A$ and $F$. For Hamiltonian systems, this guarantees the conservation of the corresponding Hamiltonian at each time step, see \cite{Celledoni}.

For elastodynamics, we apply this averaging only on the elastic energy
\begin{equation*}
 W_{\mathrm{av}}(F;A):=W(A)+\Psi(F;A),\quad\text{where}\quad
 \Psi(F;A):=\int_0^1\frac{W(F_s)-W(A)}{s}\,\d s,
\end{equation*}
which naturally leads to the average stress introduced above. In contrast to classical AVF methods, here, we do not average the kinetic part which allows us to gain the control on successive velocity increments, needed to pass to the limit in our time-discrete scheme. This approach has been motivated by work of Tzavaras and the authors in convex thermoelasticity \cite{KTV26} where a similar averaging argument was used on the temperature to ensure entropy dissipation. No averaging of the energy was required in \cite{KTV26} due to convexity assumptions. An extension to the non-convex case for thermoelasticity is the subject of current work by the authors and lies outside the scope of the present paper. We also remark that a relevant approach is alluded to in \cite{CR04} for isothermal elasticity. However, no details are provided and the argument requires an additional compatibility condition between the quasiconvex envelope of the original and the averaged energies. 

In this paper, we prove existence of dissipative measure-valued solutions without any convexity or compatibility assumptions on $W$. Although the averaged energy inherits the coercivity of $W$, the absence of quasiconvexity prevents us, in general, from obtaining minimisers at each time step. In order to overcome this obstacle, we use a version of Ekeland's variational principle \cite{Eke74} to select approximate minimisers. We show that these approximate minimisers satisfy a discrete version of the balance of linear momentum up to a vanishing error, whose contribution to the energy balance vanishes in the limit. In addition to that, almost minimality enriches our scheme with a selection property for the Young measure solution. In particular, we show that the support of the measure excludes deformation gradients violating the Legendre-Hadamard condition, even if the latter is not imposed on the energy $W$.

A key ingredient for the derivation of the selection property discussed above is the control of the successive deformation gradients, which is not provided by the control of the averaged energy. To compensate for this, we introduce the penalty
\begin{equation}\label{int:pen}
     P(Z)=\frac\beta p|Z|^p,
\end{equation}
in the incremental minimisation. The introduction of such a penalisation motivates us to investigate the connection of our scheme with systems in elastodynamics with linear Kelvin--Voigt viscocity,
\begin{equation}\label{eq:intro_viscous}
  \partial_t F=\nabla v,\qquad
  \partial_t v=\dv DW(F)+\varepsilon\Delta v.
\end{equation}
Indeed, in view of the kinematic equation above, adding to the penalty \eqref{int:pen} a quadratic term of the form $\frac{\varepsilon}{2h}|Z|^2$ gives rise to the corresponding viscous stress. The latter allows us to construct dissipative measure-valued solutions by first letting the time step tend to zero and subsequently passing to the vanishing viscosity limit. 

In our construction, we use Ekeland's variational principle to treat the possible lack of minimisers at each time step. However, whenever $W$ is quasiconvex, we show that the averaging procedure preserves quasiconvexity and the incremental minimisation problem admits exact minimisers. Then, both the discrete balance of linear momentum and the discrete energy identity hold exactly while the loss of mechanical energy arises entirely from the velocity and strain increments. If one allows strengthening of the quasiconvexity condition, then weak-strong uniqueness result for these dissipative measure-valued solutions holds by \cite{KS19}.

Lastly, despite the fact that the initial data are attained weakly, oscillations of the deformation gradients might lead to an instant loss of mechanical energy. We show, however, that this loss is bounded by the initial relaxation gap, i.e.
\[
 0\leq E_0-E(0+)\leq\int_\Omega
 \big[W(F^0)-QW(F^0)\big]\dx
\]
and provide a specific example illustrating how almost minimality may lead to the
instantaneous formation of oscillations even in the presence of
a stationary classical solution.

The paper is organised as follows: in Section \ref{sec:dmv} we present the definition of dissipative measure-valued solutions and state our main result in Theorem \ref{thm:main}. In Section \ref{sec:scheme}, we introduce the appropriate energies and prove some auxiliary results which are used in the sequel. Section \ref{sec:proof-prop}, introduces the discrete minimisation problem and establishes the corresponding discrete estimates. This section also contains the selection via Ekeland's variational principle. Section \ref{sec:proof-main} is devoted to the proof of our main theorem, Theorem \ref{thm:main} and includes the proof of the support property of our measure-valued solutions, under a vanishing penalisation. Section \ref{sec:gap}, contains the discussion around the potential initial energy gap and presents a concrete example. In Section \ref{sec:viscous}, we connect our work to vanishing viscosity limits, while Section \ref{sec:qc} treats the quasiconvex case where Ekeland's principle is no longer required.

\section{Preliminaries}\label{sec:dmv}

Let $\Omega=\T$ be the flat torus of unit volume, with $d=2,3$, and
let $Q_T=(0,T)\times\Omega$, where $T>0$. We consider the equations
of isothermal elastodynamics
\begin{equation}\label{eq:system}
  \partial_t F=\nabla v,\qquad
  \partial_t v=\dv S(F)
  \quad\text{in }Q_T,\qquad
  (v,F)|_{t=0}=(v^0,F^0),
\end{equation}
where $F=\nabla y$ is the deformation gradient, $v=\partial_t y$ is
the velocity, and $\Sigma=DW$ is the first Piola--Kirchhoff stress.
We use the conventions
\[
  (\nabla v)_{i\alpha}=\partial_\alpha v_i,\qquad
  (\dv S)_i=\sum_\alpha\partial_\alpha S_{i\alpha},\qquad
  A:B=\sum_{i,\alpha}A_{i\alpha}B_{i\alpha}.
\]

Take $p\ge 2$. We assume that $W:\R^{d\times d}\to\R$ satisfies the following:
\begin{enumerate}[(W1)]
\item\label{W1} $W\in C^1(\R^{d\times d})$;
\item\label{W2} $c|F|^p-C\le W(F)\le C(1+|F|^p),\quad $ for all
$F\in\R^{d\times d}$;
\item\label{W3} $|DW(F)|\le K_\Sigma(1+|F|^{p-1}),\quad $ for all
$F\in\R^{d\times d}$.
\end{enumerate}
We note that (W3) is a direct consequence of (W2) if $W$ is assume to be quasiconvex.

Let $\Omega$ be the unit cube $(0,1)^d$, or any translation of it, with
opposite faces identified. Throughout, we write $L^r(\Omega)$,
$C^k(\Omega)$ and $W^{1,p}(\Omega)$ for the corresponding periodic
spaces. Thus $C^k(\Omega)$ consists of the restrictions to $\Omega$
of functions $\psi\in C^k(\R^d)$ such that
\[
  \partial^\alpha\psi(x+z)=\partial^\alpha\psi(x),
  \quad\text{for all }x\in\R^d,\ z\in\Zz^d,\quad\text{and}\quad |\alpha|\le k .
\]
For $p'=p/(p-1)$, we denote the norm $L^r(\Omega)$ by 
$\|\cdot\|_r$, and we denote 
\[
  X=W^{1,p}(\Omega;\Rd),\quad\text{and}\quad
  Y=L^2(\Omega;\Rd)\times L^p(\Omega;\R^{d\times d}),
\]
with
\[
  \|v\|_X=\|v\|_p+\|\nabla v\|_p,\quad\text{and}\quad
  \|(v,F)\|_Y=\|v\|_2+\|F\|_p .
\]
We write the discrete states in the order $(v,F)\in Y$ and denote
the dual of $X$ by $X^*$.

For the initial data we assume
\begin{equation*}\tag{D}\label{D}
  y^0\in X,\qquad F^0=\nabla y^0,\qquad v^0\in L^2(\Omega;\Rd),
\end{equation*}
while the mechanical energy density and the initial energy are denoted by
\[
  e(v,F)=W(F)+\tfrac12|v|^2,\quad\text{and}\quad
  E_0=\int_\Omega e(v^0,F^0)\dx .
\]
For smooth solutions, \eqref{eq:system} gives
$\partial_t e(v,F)=\dv(v^\top S(F))$, so space integration and periodicity provides conservation of the total energy. For weaker notions of solutions, we must account for both oscillations of $(v,F)$ and concentration of the mechanical energy.

\subsection{Dissipative measure-valued solutions}

We write $Z=\R^d\times\R^{d\times d}$, with $\xi$ denoting the velocity and $\lambda$ the deformation
gradient. For a probability measure
$\nu_{t,x}$ on $Z$, we write
\[
  \langle\nu_{t,x},g\rangle
  =\int_Z g(\xi,\lambda)\,\d\nu_{t,x}(\xi,\lambda)
\]
whenever the integral exists.

\begin{definition}\label{def:dmv}
A \emph{dissipative measure-valued solution}  of
\eqref{eq:system} with initial data \eqref{D} consists of a motion
$y$, a probability measure $\nu=(\nu_{t,x})$ on $Z$, and a
nonnegative finite Radon measure $\gamma$ on $[0,T]\times\Omega$,
with the following properties.
\begin{enumerate}[(1)]
\item \emph{Motion and barycentres.}
The moments of $\nu$ satisfy
\[
  \esssup_{0<t<T}\int_\Omega
  \langle\nu_{t,x},|\lambda|^p+|\xi|^2\rangle\dx<\infty .
\]
The motion $y$ belongs to
$L^\infty(0,T;X)\cap W^{1,\infty}(0,T;L^2(\Omega;\Rd))$ and
satisfies
\[
  \nabla y=\ove F=\langle\nu,\lambda\rangle,\qquad
  \partial_t y=\ove v=\langle\nu,\xi\rangle
  \quad\text{a.e.\ in }Q_T,\quad\text{and}\quad
  y(0)=y^0\quad\text{in }L^2(\Omega;\Rd).
\]

\item \emph{Generating sequence and energy concentration.}
There exists a sequence of motions $(Y_k)_k$ satisfying
\[
  \sup_k\left(
    \|Y_k\|_{L^\infty(0,T;X)}
    +\|\partial_tY_k\|_{L^\infty(0,T;L^2)}
    +\|\partial_t\nabla Y_k\|_{L^\infty(0,T;H^{-1})}
  \right)<\infty,
\]
such that $(\partial_tY_k,\nabla Y_k)$ generates $\nu$. Hence,
for every bounded continuous $g:Z\to\R$,
\[
  g(\partial_tY_k, \nabla Y_k)
  \overset{*}{\weak}\langle\nu,g\rangle,
  \quad\text{in }L^\infty(Q_T).
\]
The mechanical energies satisfy
\[
  e(\partial_tY_k,\nabla Y_k)\dx\dt
  \overset{*}{\weak}
  \langle\nu,e\rangle\dx\dt+\gamma,
  \quad\text{in }\mathcal M([0,T]\times\Omega).
\]

\item \emph{Equations.}
For $\ove{DW}=\langle\nu,DW(\lambda)\rangle$,
\begin{align}
  \int_{Q_T}
    \bigl(\ove F:\partial_t\Phi-\ove v\cdot\dv\Phi\bigr)\dx\dt
    +\int_\Omega F^0:\Phi(0)\dx
    &=0,\label{eq:dmv-kin}\\
  \int_{Q_T}
    \bigl(\ove v\cdot\partial_t\phi-\ove{DW}:\nabla\phi\bigr)\dx\dt
    +\int_\Omega v^0\cdot\phi(0)\dx
    &=0,\label{eq:dmv-mom}
\end{align}
for $\Phi\in C_c^1([0,T)\times\Omega;\R^{d\times d})$ and
$\phi\in C_c^1([0,T)\times\Omega;\Rd)$.
\vspace{0.2cm}
\item \emph{Energy inequality.}
\begin{equation}\label{eq:dmv-energy}
  E_0\chi(0)
  +\int_{Q_T}\chi'(t)\langle\nu_{t,x},e\rangle\dx\dt
  +\int_{[0,T]\times\Omega}\chi'(t)\,\d\gamma(t,x)
  \ge0 ,
\end{equation}
for every nonnegative $\chi\in C_c^1([0,T))$
\end{enumerate}
\end{definition}

\vspace{0.4cm}

\noindent Combining the bounds in Definition \ref{def:dmv}\textup{(2)} with
\textup{(W\ref{W2})} we get that $\gamma(I\times\Omega)\lesssim |I|$ for every
Borel set $I\subset[0,T]$. Denote by $\gamma_t(\Omega)$ the density
of the time marginal of $\gamma$, and then the total mechanical energy can be written as
\[
  E(t)=\int_\Omega\langle\nu_{t,x},e\rangle\dx+\gamma_t(\Omega),
  \quad\text{for almost every }t\in(0,T).
\]
Then, \eqref{eq:dmv-energy} reads
\[
  E_0\chi(0)+\int_0^T E(t)\chi'(t)\dt\ge0 .
\]

\vspace{0.4cm}

We now state the main result of the manuscript which provides solutions in the sense of Definition \ref{def:dmv} for the system of isothermal elastodynamics \eqref{eq:system}, without making any convexity assumptions on $W$. We prove this through a minimising movement approach, where interpolants of almost minimisers of an averaged version of the total energy $e$, generate the
Young measure $\nu$.

\begin{theorem}[Existence of dissipative measure-valued solutions]\label{thm:main}
Assume \textup{(W\ref{W1})}--\textup{(W\ref{W3})} and \eqref{D}.
Then \eqref{eq:system} admits a dissipative measure-valued solution in the sense of Definition \ref{def:dmv}.
\end{theorem}

\section{The averaged energy and stress}\label{sec:scheme}

In the energy conserving scheme for adiabatic thermoelasticity proposed in \cite{KTV26}, the sign of the relative energy
plays an essential role. In particular, in order to compute how much mechanical energy decreases in each step, one has to estimate the corresponding work assigned to that change, i.e.
\[
 DW(F):(F-A)=W(F)-W(A)+W(A\,|\,F),
\]
where $A$ is the old and $F$ is the new strain, and
\[
 W(A\,|\,F)=W(A)-W(F)-DW(F):(A-F).
\] 
Under uniform convexity assumptions, it holds that 
\[
W(A\,|\,F)\ge\frac{\kappa}{2}|F-A|^2,
\]
and so the mechanical energy in every step decreases by
$\frac12|v^j-v^{j-1}|^2+W(A\,|\,F)\ge 0$. 

In our case $W$ need not be convex. The relative energy may then be
negative, and the above estimate no longer implies
mechanical energy dissipation. We can overcome this difficulty by asking
the work of the stress to agree exactly with the change in stored
energy. Indeed, writing $F_s=A+s(F-A)$, we have
\[
 W(F)-W(A)=\int_0^1\frac{\d}{\d s}W(F_s)\,\d s
 =\left(\int_0^1 DW(F_s)\,\d s\right):(F-A).
\]
Thus, the work of the averaged stress equals the LHS of the above equation regardless of the sign of the relative energy $W(A|F)$.

To obtain the discrete balance of linear momentum as an Euler--Lagrange
equation, we seek an elastic energy $W_\mathrm{av}$ satisfying
\[
 D_F W_{\mathrm{av}}(F;A)=\Sigma_{\mathrm{av}}(F;A)
 =\int_0^1 DW(F_s)\,\d s .
\]
Since $D_F[W(F_s)]=sDW(F_s)$, we set
\begin{equation}\label{eq:Psi}
 W_{\mathrm{av}}(F;A)=W(A)+\Psi(F;A),\quad\text{where}\quad
 \Psi(F;A)=\int_0^1\frac{W(F_s)-W(A)}{s}\,\d s .
\end{equation}

\begin{lemma}[Averaged stress and work]\label{lem:Psi}
Assume \textup{(W\ref{W1})} and \textup{(W\ref{W3})}. Then
 $\Psi\in C^{1}(\R^{d\times d}\times\R^{d\times d})$, and for all $A,Z\in\R^{d\times d}$,
\begin{equation}\label{eq:A1}
\begin{gathered}
D_F\Psi(A+Z;A)=\Sigma_{\mathrm{av}}(A+Z;A)=\int_0^1DW(A+sZ)\,\d s,\\
\Sigma_{\mathrm{av}}(A+Z;A):Z=W(A+Z)-W(A).
\end{gathered}
\end{equation}
In addition, there exists $C_\Sigma>0$ such that
\begin{equation}\label{eq:A2}
\begin{aligned}
 |\Psi(A+Z;A)|&\le C_\Sigma\left((1+|A|^{p-1})|Z|+\frac{|Z|^p}{p^2}\right),\\
 |\Sigma_{\mathrm{av}}(A+Z;A)|&\le C_\Sigma\left(1+|A|^{p-1}+\frac{|Z|^{p-1}}p\right).
\end{aligned}
\end{equation}
\end{lemma}

\begin{proof}
The regularity of $\Psi$ is a direct consequence of the fundamental theorem of calculus. To prove \eqref{eq:A2}, we first estimate the averaged stress. Since
$p-1\ge1$, convexity of $r\mapsto r^{p-1}$ gives
\[
 |A+sZ|^{p-1}\le (|A|+s|Z|)^{p-1}
 \le 2^{p-2}\big(|A|^{p-1}+s^{p-1}|Z|^{p-1}\big).
\]
Hence, by \textup{(W\ref{W3})},
\[
\begin{aligned}
 |\Sigma_{\mathrm{av}}(A+Z;A)|
 \le K_\Sigma\int_0^1\big(1+|A+sZ|^{p-1}\big)\,\d s&\lesssim \left(1+|A|^{p-1}
              +|Z|^{p-1}\int_0^1s^{p-1}\,\d s\right)\\
 &=C_\Sigma\left(1+|A|^{p-1}+\frac{|Z|^{p-1}}p\right).
\end{aligned}
\]
Since $\Psi(A;A)=0$ and $D_F\Psi=\Sigma_{\mathrm{av}}$,
by integrating again along the segment from $A$ to $A+Z$ we find that
\[
\begin{aligned}
 |\Psi(A+Z;A)|
 =\left|\int_0^1\Sigma_{\mathrm{av}}(A+sZ;A):Z\,\d s\right|&\lesssim |Z|\int_0^1
       \left(1+|A|^{p-1}+\frac{s^{p-1}|Z|^{p-1}}p\right)\,\d s\\
 &=C_\Sigma\left((1+|A|^{p-1})|Z|+\frac{|Z|^p}{p^2}\right).
\end{aligned}
\]
\end{proof}

As discussed above, the work of the averaged stress gives exactly the change in stored
energy, however it provides no control of the increment $F-A$.
In the sequel, we overcome this by introducing a penalty compensating for this lack of control. Before doing so, we show that
for fixed $A$ the averaged energy is already coercive in $F$.

\begin{lemma}[Coercivity of the averaged energy]\label{lem:averaged-coercivity}
Assume \textup{(W\ref{W1})}--\textup{(W\ref{W3})}. There exist $c,C>0$ such that
\begin{equation}\label{eq:averaged-coercivity}
 c|Z|^p-C(1+|A|^p)
 \le \Psi(A+Z;A)\le C(1+|A|^p+|Z|^p).
\end{equation}
In particular, for each $A$ both $\Psi(F;A)$ and $W_{\mathrm{av}}(F;A)$
are coercive in $F$.
\end{lemma}

\begin{proof}
The upper bound follows from \eqref{eq:A2} and Young's inequality.
For the lower bound we first observe that
\begin{equation}\label{eq:increment-lower}
 W(A+H)-W(A)\ge c_0|H|^p-C(1+|A|^{p-1})|H|
\end{equation}
for some $c_0>0$. Indeed, by \textup{(W\ref{W2})} and
$|A+H|^p\ge 2^{1-p}|H|^p-|A|^p$,
\[
 W(A+H)-W(A)\ge c_0|H|^p-C(1+|A|^p).
\]
If $|H|\ge 1+|A|$, then $1+|A|^p\le(1+|A|^{p-1})|H|$, which gives
\eqref{eq:increment-lower}. If $|H|<1+|A|$, we use \textup{(W\ref{W3})}
to obtain
\[
 |W(A+H)-W(A)|
 \le |H|\int_0^1|DW(A+tH)|\dt
 \le C(1+|A|^{p-1})|H|.
\]
    In this case $|H|^p\le C(1+|A|^{p-1})|H|$ as well. For a possibly larger $C$ this concludes
\eqref{eq:increment-lower}.

For $H=sZ$, we divide  and integrate over $s$ to infer that
\[
 \begin{aligned}
 \Psi(A+Z;A)
 \ge c_0|Z|^p\int_0^1s^{p-1}\,\d s-C(1+|A|^{p-1})|Z|\ge \frac{c_0}{2p}|Z|^p-C(1+|A|^p),
 \end{aligned}
\]
where we used Young's inequality and $(p-1)p'=p$. The assertion for
$W_{\mathrm{av}}$ follows from $W_{\mathrm{av}}(F;A)=W(A)+\Psi(F;A)$
and $|F-A|^p\ge 2^{1-p}|F|^p-|A|^p$.
\end{proof}

Our goal is to derive energy estimates for a time discretisation. To this aim, we need to sum the work of the stress over successive time intervals.
If $F^j$ is the deformation gradient at time $t_j$, we use
the averaged stress \eqref{eq:A1} to infer that
\[
 \sum_{j=1}^M\Sigma_{\mathrm{av}}(F^j;F^{j-1}):(F^j-F^{j-1})
 =W(F^M)-W(F^0),
\]
which is not enough to provide an estimate on the differences $F^j-F^{j-1}$. Such an
estimate is needed to replace $\Sigma_{\mathrm{av}}$
by $DW$ as the time step tends to zero.

For this reason we add to the averaged energy the penalty
\begin{equation}\label{eq:penalty}
 P(Z)=\frac\beta p|Z|^p,
\end{equation}
where $\beta >0$. Since $DP(Z):Z=\beta|Z|^p$, its contribution to the
work over the first $M$ time intervals is
\[
 \beta\sum_{j=1}^M |F^j-F^{j-1}|^p.
\]
This is the term that allows us to estimate the successive
differences in the discrete energy balance. The role of the penalty will become clear in
Section \ref{sec:discrete}, where we define the incremental minimisation and derive the discrete energy estimates.

We define the auxiliary energy and its stress by
\begin{equation}\label{eq:auxiliary}
\begin{aligned}
 \widetilde W(F;A)&=W_{\mathrm{av}}(F;A)-W(A)+P(F-A)
                  =\Psi(F;A)+P(F-A),\\
 \widetilde\Sigma(F;A)&=D_F\widetilde W(F;A)
                  =\Sigma_{\mathrm{av}}(F;A)+DP(F-A).
\end{aligned}
\end{equation}
Observe that, $\widetilde W(A;A)=0$.

\begin{lemma}[Bounds on the auxiliary energy]\label{lem:auxiliary}
Assume \textup{(W\ref{W1})}--\textup{(W\ref{W3})}. There exist $c,C>0$ such that, for every $A,Z\in\R^{d\times d}$,
\begin{equation}\label{eq:A3}
\begin{aligned}
 \left(c+\frac\beta p\right)|Z|^p-C(1+|A|^p)&\leq\,\, \widetilde W(A+Z;A) \,\,\leq C(1+|A|^p+|Z|^p)\\
 |\widetilde\Sigma(A+Z;A)|
 &\le C(1+|A|^{p-1}+|Z|^{p-1}).
\end{aligned}
\end{equation}
Moreover,
\begin{equation}\label{eq:work}
 \widetilde\Sigma(A+Z;A):Z
 =W(A+Z)-W(A)+\beta|Z|^p .
\end{equation}
\end{lemma}

\begin{proof}
Adding $P(Z)$ to \eqref{eq:averaged-coercivity}
gives the first two estimates. The bounds in terms of $F$
follow upon setting $Z=F-A$ and using the triangle inequality. Since $p\ge2$,
\[
 |DP(Z)|=\beta|Z|^{p-1}
 \le C(1+|Z|^{p-1}).
\]
Finally, \eqref{eq:work} is a consequence of \eqref{eq:A1}.
\end{proof}

\section{The discrete minimisation problem}\label{sec:proof-prop}
\noindent

We are now in a position to use the auxiliary energy to formulate a minimisation problem
for the velocity and the deformation gradient at each time step. Since the infimum need not be attained, we appeal to Ekeland's variational principle to select approximate minimisers. To this aim, for $N\in\Nz$, let $h=T/N$, $t_j=jh$ and $I_j=(t_{j-1},t_j]$, $j=1,\ldots,N$. 

For each time step, given $(v^{j-1},F^{j-1})\in Y$, we define the spaces
\begin{equation}\label{eq:admissible}
 \mathcal A_j=\left\{(v,F)\in Y:
    \frac{F-F^{j-1}}{h}=\nabla v
    \ \text{in }\mathcal D'(\Omega;\R^{d\times d})\right\}.
\end{equation}
We consider the minimisation problem
\begin{align}\label{eq:discrete minimisation}
 m_j=\inf_{(v,F)\in\mathcal A_j}\mathcal J_j(v,F),
\end{align} 
where
\begin{equation}\label{eq:discrete energy}
\begin{aligned}
 \mathcal J_j(v,F)
 &=\int_\Omega\left[\frac12|v-v^{j-1}|^2+
                   \widetilde W(F;F^{j-1})\right]\dx\\
 &=\int_\Omega\left[\frac12|v-v^{j-1}|^2+
    \Psi(F;F^{j-1})+P(F-F^{j-1})\right]\dx .
\end{aligned}
\end{equation}

Note that the above constraint means that
\begin{equation}\label{eq:constraint-weak}
 \int_\Omega(F-F^{j-1}):\Phi\dx=-h\int_\Omega v\cdot\dv\Phi\dx,
 \quad\Phi\in C^\infty(\Omega;\R^{d\times d}).
\end{equation}
In particular $(0,A)\in\mathcal A_j$. For each $\Phi$ the two sides in \eqref{eq:constraint-weak} are weakly continuous on $Y$, so $\mathcal A_j$ is weakly closed and affine.

\subsection{Selection by Ekeland's variational principle}

Without a quasiconvexity assumption on $W$, we cannot in general
expect the infimum in \eqref{eq:discrete minimisation} to be attained.
We hence use Ekeland's variational principle to select approximate
minimisers which satisfy the discrete momentum equation up to an
arbitrarily small error.

Let $(v,F)\in\mathcal A_j$. By \eqref{eq:admissible},
$\nabla v=(F-F^{j-1})/h$ in the sense of distributions. By
Poincar\'e's inequality we obtain that
\[
 \|v\|_p\le\left|\int_\Omega v\dx\right|
       +\frac{C_P}{h}\|F-F^{j-1}\|_p,
\]
and, since we work on the torus, it follows that $v\in X$ and
\begin{equation}\label{eq:graph-bound}
 \|v\|_X\lesssim\|v\|_2+\frac{1}{h}\|F-F^{j-1}\|_p .
\end{equation}
Conversely, $(v,F^{j-1}+h\nabla v)\in\mathcal A_j$ for every $v\in X$.
We endow $\mathcal A_j$ with the distance
\begin{equation}\label{eq:graph-metric}
 d_h\big((v_1,F_1),(v_2,F_2)\big)
 =\|v_1-v_2\|_p+\frac1h\|F_1-F_2\|_p
 =\|v_1-v_2\|_X,
\end{equation}
where the last equality follows from $F_1-F_2=h\nabla(v_1-v_2)$.
Thus $v\mapsto(v,F^{j-1}+h\nabla v)$ is an isometry of $X$ onto
$\mathcal A_j$ and $(\mathcal A_j,d_h)$ is complete.

By \eqref{eq:A3} and the fundamental theorem of calculus,
\[
 \begin{aligned}
 |\widetilde W(F_1;F^{j-1})-\widetilde W(F_2;F^{j-1})|\lesssim \big(1+|F^{j-1}|^{p-1}+|F_1|^{p-1}+|F_2|^{p-1}\big)
             |F_1-F_2|.
 \end{aligned}
\]
H\"older's inequality and $p\ge2$ therefore imply that $\mathcal J_j$
is continuous with respect to $d_h$. In addition, \eqref{eq:A3} and
$\frac12|v-v^{j-1}|^2\ge\frac14|v|^2-\frac12|v^{j-1}|^2$, give that
\begin{equation}\label{eq:A4}
 \begin{aligned}
 \mathcal J_j(v,F)
 \ge \tfrac14\|v\|_2^2+c\|F-F^{j-1}\|_p^p-\tfrac12\|v^{j-1}\|_2^2-C(1+\|F^{j-1}\|_p^p).
 \end{aligned}
\end{equation}
Then from \eqref{eq:graph-bound} and \eqref{eq:A4} we have that there
exists a constant $M_j=M_j(h,v^{j-1},F^{j-1})>0$ such that 
\begin{equation}\label{eq:A5}
 (v,F)\in\mathcal A_j,\,\,\,\text{with}\quad \mathcal J_j(v,F)\le m_j+1
 \quad\Longrightarrow\quad \|v\|_X\le M_j .
\end{equation}

 We then define $\mathcal R_j(v,F)\in X^*$ by
\begin{equation}\label{eq:pair-error}
\begin{aligned}
 \mathcal R_j(v,F)[\phi]
 &:=\left.\frac{\d}{\d t}\mathcal J_j(v+t\phi,F+th\nabla\phi)\right|_{t=0}\\&=\int_\Omega\big[(v-v^{j-1})\cdot\phi
       +h\widetilde\Sigma(F;F^{j-1}):\nabla\phi\big]\dx .
\end{aligned}
\end{equation}

For an approximate minimiser, $\mathcal R_j(v,F)/h$ is the residual
in the discrete momentum equation. To derive the energy estimate,
we take $\phi=v$ in \eqref{eq:pair-error}, so that the stress is
paired with $h\nabla v=F-F^{j-1}$. The residual then contributes
the work $\mathcal R_j(v,F)[v]$ over the displacement $hv$.
We therefore use \eqref{eq:A5} to choose the parameter in Ekeland's
variational principle so that both $\|\mathcal R_j(v,F)\|_{X^*}$
and $|\mathcal R_j(v,F)[v]|$ are small. This is the aim of the next Lemma.

\begin{lemma}[Selection at a fixed time step]\label{lem:selection}
For every $\eps>0$ there exists $(v,F)\in\mathcal A_j$ such that
\begin{equation}\label{eq:A7}
 0\le\mathcal J_j(v,F)-m_j\le\eps,\quad\text{and}\quad
 (1+\|v\|_X)\|\mathcal R_j(v,F)\|_{X^*}\le\eps .
\end{equation}
\end{lemma}

\begin{proof}
Let $M_j$ be as in \eqref{eq:A5} and set
\begin{equation}\label{eq:ekeland-radius}
 \rho=\min\left\{1,\frac{\eps}{1+M_j}\right\}.
\end{equation}
By the definition of $m_j$, we can choose an admissible pair $(v,F)\in\mathcal A_j$
at which $\mathcal J_j$ is at most $m_j+\rho$.
Since $\mathcal J_j$ is continuous and bounded from below on the complete
metric space $(\mathcal A_j,d_h)$, we apply Ekeland's variational
principle \cite{Eke74} to obtain that
\[
 m_j\le\mathcal J_j(v,F)\le m_j+\rho
\]
and, for every $(\tilde v,\tilde F)\in\mathcal A_j$,
\begin{equation}\label{eq:ekeland-tilt}
 \mathcal J_j(v,F)\le\mathcal J_j(\tilde v,\tilde F)
       +\rho\,d_h\big((v,F),(\tilde v,\tilde F)\big).
\end{equation}
Since $\rho\le\min\{1,\eps\}$, the first estimate in \eqref{eq:A7}
follows while \eqref{eq:A5} gives $\|v\|_X\le M_j$.

For $\phi\in X$ and $t>0$, the pair $(v+t\phi,F+th\nabla\phi)$
is admissible and, by \eqref{eq:graph-metric}, its distance from
$(v,F)$ is exactly $t\|\phi\|_X$. Hence \eqref{eq:ekeland-tilt} gives
\[
 \frac{\mathcal J_j(v+t\phi,F+th\nabla\phi)-\mathcal J_j(v,F)}{t}
 \ge -\rho\|\phi\|_X .
\]
Letting $t\to 0$ and using \eqref{eq:pair-error}, we obtain
\[
\mathcal R_j(v,F)[\phi]\ge-\rho\|\phi\|_X.
\]
Repeating the argument for $-\phi$ we infer that $\|\mathcal R_j(v,F)\|_{X^*}\le\rho$, and so
\[
 (1+\|v\|_X)\|\mathcal R_j(v,F)\|_{X^*}
 \le (1+M_j)\rho\le\eps .
\]
\end{proof}

Now fix $h$ and $j$, let $(\tilde v_k,\tilde F_k)$ be an infimising
sequence of \eqref{eq:discrete minimisation}. Set
\[
 \rho_k=\big(\mathcal J_j(\tilde v_k,\tilde F_k)-m_j+1/k\big)^{1/2}.
\]
Then, Ekeland's variational principle for $\eps_k=(1+M_j)\rho_k$
together with \eqref{eq:A5}, give us a sequence $(v_k,F_k)$ which satisfies \eqref{eq:A7} for $k$ large enough. Then, by \eqref{eq:graph-metric} and $p\ge2$,
\[
 \|v_k-\tilde v_k\|_2+\|F_k-\tilde F_k\|_p
 \le (1+h)\rho_k\longrightarrow0 .
\]
Thus both sequences generate the same Young measure whenever one of
them does. We can thus use this Ekelands estimate to improve the behavior of an infimising sequence in a way that the new sequence not only generates the same YM but also satisfies the approximate momentum equation.

\vspace{0.3cm}

\noindent For the pair $(v^j,F^j)$ selected at the $j$th time step by
Lemma \ref{lem:selection}, we write
\begin{equation}\label{eq:residual}
 R^j:=\mathcal R_j(v^j,F^j)\in X^*,\qquad
 r_j:=R^j(v^j).
\end{equation}

\begin{proposition}\label{prop:ekeland}
Assume \textup{(W\ref{W1})}--\textup{(W\ref{W3})}. For every $1\le j\le N=hT$ there exist $(v^j,F^j)\in\mathcal A_j$ and deformations $y^j$ such that
\begin{equation}\label{eq:select}
\begin{gathered}
 J_j(v^j,F^j)\le h^2+m_j,\qquad
 (1+\|v^j\|_X)\|R^j\|_{X^*}\le h^2,\\
 y^j=y^{j-1}+hv^j,\qquad F^j=\nabla y^j .
\end{gathered}
\end{equation}
In particular $\|R^j\|_{X^*}\le h^2$ and $|r_j|\le h^2$.
\end{proposition}

\begin{proof}
Assume $(v^{j-1},F^{j-1})\in Y$ with $F^{j-1}=\nabla y^{j-1}$. Taking $\eps=h^2$ in Lemma \ref{lem:selection} we infer the estimates in the first line of \eqref{eq:select}. By \eqref{eq:graph-bound}, $v^j\in X$ and
\[
 \nabla(y^{j-1}+hv^j)=F^{j-1}+h\nabla v^j=F^j .
\]
Moreover,
\[
 |r_j|\le\|R^j\|_{X^*}\|v^j\|_X
 \le h^2\frac{\|v^j\|_X}{1+\|v^j\|_X}\le h^2 .
\]
\end{proof}

\subsection{Discrete equations and a priori estimates}\label{sec:discrete}

Fix $j\in\mathbb{N}$ and let $(v^j,F^j)$ be the pair of Proposition \eqref{prop:ekeland}. Denote the discrete stresses by
\begin{align}
 S_{\mathrm{av}}^j:=\Sigma_{\mathrm{av}}(F^j;F^{j-1}),\qquad
 S^j:=S_{\mathrm{av}}^j+DP(F^j-F^{j-1}),
 \end{align}
 while the total discrete internal energy is defined as
 \begin{align*}
     E^j=\int_\Omega e(v^j,F^j)\dx,\qquad E^0=E_0.
 \end{align*}
 In addition we introduce the discrete dissipation density via
 \begin{align}
 D^j=\tfrac12|v^j-v^{j-1}|^2+\beta|F^j-F^{j-1}|^p.
 \end{align}
 In what follows $C$ is independent of $N$ and of the choice in \eqref{eq:select}.

\begin{proposition}\label{prop:scheme}
Under the hypotheses of Proposition \ref{prop:ekeland}, every sequence satisfying \eqref{eq:select} has the following properties.
\begin{enumerate}[(1)]
\item \emph{Discrete equations.} For $1\le j\le N$,
\begin{equation}\label{eq:disc-eq}
\begin{aligned}
 \frac{F^j-F^{j-1}}h&=\nabla v^j,\\
 \frac{v^j-v^{j-1}}h&=\dv S^j+\frac{R^j}{h},
\end{aligned}
\end{equation}
in $X^*$. Moreover 
\[
(1+\|v^j\|_X)\|h^{-1}R^j\|_{X^*}\le h.
\]
\item \emph{Discrete energy identity.} For $r_j=R^j(v^j)$,
\begin{equation}\label{eq:energy-step}
E^j+\int_\Omega D^j\dx=E^{j-1}+r_j,\quad\text{with}\quad |r_j|\le h^2.
\end{equation}
\item \emph{Uniform bounds.} There is a constant $C$ independent of $N$ such that
\begin{equation}\label{eq:unif}
\begin{aligned}
 \max_{0\le j\le N}\big(\|v^j\|_2^2+\|F^j\|_p^p\big)+\sum_{j=1}^N\Big(\|v^j-v^{j-1}\|_2^2
                     +\|F^j-F^{j-1}\|_p^p\Big)\le C .
\end{aligned}
\end{equation}
In addition,
\begin{equation}\label{eq:nodal-motion}
 \max_{0\le j\le N}\|y^j\|_X+\sum_{j=1}^N|E^j-E^{j-1}|\le C .
\end{equation}
\item \emph{Control of the stresses.} We have
\begin{equation}\label{eq:nodal-stress}
\begin{gathered}
 \max_{1\le j\le N}
 \big(\|S_{\mathrm{av}}^j\|_{p'}+\|DW(F^j)\|_{p'}
      +\|DP(F^j-F^{j-1})\|_{p'}+\|S^j\|_{p'}\big)\le C,\\
 \max_{1\le j\le N}
 \left(\left\|\frac{v^j-v^{j-1}}{h}\right\|_{X^*}
      +\left\|\frac{F^j-F^{j-1}}{h}\right\|_{H^{-1}}\right)\le C.
\end{gathered}
\end{equation}
\end{enumerate}
\end{proposition}

\begin{proof}
For (1), the first equation in \eqref{eq:disc-eq} follows by density in \eqref{eq:admissible}. By \eqref{eq:pair-error} and \eqref{eq:select}, for every $\phi\in X$, we have that
\begin{equation}\label{eq:A8}
\begin{aligned}
 R^j(\phi)=\int_\Omega\big[(v^j-v^{j-1})\cdot\phi+hS^j:\nabla\phi\big]\dx,\qquad
 |R^j(\phi)|\le\frac{h^2\|\phi\|_X}{1+\|v^j\|_X}.
\end{aligned}
\end{equation}
Dividing by $h$ yields
\[
 \int_\Omega\frac{v^j-v^{j-1}}{h}\cdot\phi\dx
 =-\int_\Omega S^j:\nabla\phi\dx+h^{-1}R^j(\phi).
\]
This proves \eqref{eq:disc-eq}. 

For (2), take $\phi=v^j$ in \eqref{eq:A8} and using $h\nabla v^j=F^j-F^{j-1}$ we obtain
\[
 \int_\Omega \big[(v^j-v^{j-1})\cdot v^j+S^j:(F^j-F^{j-1})\big]\dx=r_j .
\]
By \eqref{eq:work},
\[
\begin{aligned}
 S^j:(F^j-F^{j-1})=W(F^j)-W(F^{j-1})+\beta|F^j-F^{j-1}|^p,
\end{aligned}
\]
and since
\[
 (v^j-v^{j-1})\cdot v^j
 =\tfrac12|v^j|^2-\tfrac12|v^{j-1}|^2+\tfrac12|v^j-v^{j-1}|^2,
\]
we deduce \eqref{eq:energy-step} by Proposition \ref{prop:ekeland}.

To prove (3) let $1\le M\le N$. Summing \eqref{eq:energy-step} over
$j=1,\ldots,M$, we obtain
\begin{equation}\label{eq:energy-sum}
 E^M+\sum_{j=1}^M\int_\Omega D^j\dx
 =E_0+\sum_{j=1}^M r_j,\qquad
 \sum_{j=1}^M|r_j|\le Mh^2 \leq Th .
\end{equation}
By \textup{(W\ref{W2})},
\[
 \tfrac12\|v^M\|_2^2+c\|F^M\|_p^p
 +\sum_{j=1}^M\int_\Omega D^j\dx
 \le E_0+C+Th .
\]
Since $D^j\ge0$ we obtain
\[
 \max_{0\le j\le M}
 \big(\|v^j\|_2^2+\|F^j\|_p^p\big)\lesssim 1 .
\]
Now taking $M=N$ in the estimate above we find
\[
 \sum_{j=1}^N\Big(
 \tfrac12\|v^j-v^{j-1}\|_2^2
 +\beta\|F^j-F^{j-1}\|_p^p\Big)\lesssim 1 .
\]
The latter proves \eqref{eq:unif}.

Proposition \ref{prop:ekeland} and Step 3 give
\[
 \|y^j\|_2
 \le\|y^0\|_2+h\sum_{\ell=1}^j\|v^\ell\|_2
 \le\|y^0\|_2+CT .
\]
Since $\nabla y^j=F^j$, by Poincar\'e's inequality we know that
\[
 \|y^j\|_X\le C(\|y^j\|_2+\|F^j\|_p)\lesssim 1 .
\]
Moreover, by \eqref{eq:energy-step} and \eqref{eq:energy-sum},
\[
 \sum_{j=1}^N|E^j-E^{j-1}|
 \le\sum_{j=1}^N\int_\Omega D^j\dx
 +\sum_{j=1}^N|r_j|\le C .
\]
This proves \eqref{eq:nodal-motion}.

It remains to prove (4). By \eqref{eq:A2} and \textup{(W\ref{W3})},
\[
 |S_{\mathrm{av}}^j|+|DW(F^j)|+|DP(F^j-F^{j-1})|
 \le C\big(1+|F^{j-1}|^{p-1}+|F^j|^{p-1}\big).
\]
Since $(p-1)p'=p$,
\eqref{eq:unif} gives the required bounds on the stresses.
Finally, by \eqref{eq:disc-eq},
\[
 \begin{aligned}
 \left\|\frac{v^j-v^{j-1}}h\right\|_{X^*}
 &\le \|S^j\|_{p'}+h^{-1}\|R^j\|_{X^*}\le C,\\
 \left\|\frac{F^j-F^{j-1}}h\right\|_{H^{-1}}
 &=\|\nabla v^j\|_{H^{-1}}
 \le C\|v^j\|_2\le C .
 \end{aligned}
\]
\end{proof}

We next estimate the error incurred by replacing $S^j$ by $DW(F^j)$ in the momentum equation.

\begin{lemma}\label{lem:nodal-stress}
For $(v^j,F^j)$ as in Proposition \ref{prop:ekeland}. From \eqref{eq:select} it follows that
\begin{align}
 h\sum_{j=1}^N\|S_{\mathrm{av}}^j-DW(F^j)\|_1&\longrightarrow0,\label{eq:nodal-average}\\
 \left(h\sum_{j=1}^N\|DP(F^j-F^{j-1})\|_{p'}^{p'}\right)^{1/p'}
 &\le Ch^{1/p'}.\label{eq:nodal-penalty}
\end{align}
\end{lemma}

\begin{proof}
For $M>0$ let $\omega_M$ be the modulus of continuity of $DW$ on the closed ball of radius $M$. Fix $\eta>0$ and put
\[
 B_j=\{x:|F^j(x)|+|F^{j-1}(x)|>M\}
       \cup\{x:|F^j(x)-F^{j-1}(x)|>\eta\}.
\]
Chebyshev's inequality and \eqref{eq:unif} give
\[
 h\sum_{j=1}^N |B_j|\le C\left(M^{-p}+h\eta^{-p}\right).
\]
For $x\in B_j^c$ and $s\in[0,1]$, we have
\[
\begin{aligned}
 |F^{j-1}+s(F^j-F^{j-1})|
 &\le (1-s)|F^{j-1}|+s|F^j|\le M,\\
 |F^{j-1}+s(F^j-F^{j-1})-F^j|
 &=(1-s)|F^j-F^{j-1}|\le\eta .
\end{aligned}
\]
Since $|F^j|\le M$, the definition of the averaged stress gives
\[
\begin{aligned}
 |S_{\mathrm{av}}^j-DW(F^j)|
 \le\int_0^1
 \big|DW(F^{j-1}+s(F^j-F^{j-1}))-DW(F^j)\big|\,\d s\le\omega_M(\eta),
\end{aligned}
\]
and so
\[
 h\sum_{j=1}^N\int_{B_j^c}
 |S_{\mathrm{av}}^j-DW(F^j)|\dx
 \le T\omega_M(\eta).
\]
On $B_j$ we apply H\"older's inequality and together with \eqref{eq:nodal-stress} we infer 
\[
\begin{aligned}
 h\sum_{j=1}^N\int_{B_j}|S_{\mathrm{av}}^j-DW(F^j)|\dx&\le h\sum_{j=1}^N
     \|S_{\mathrm{av}}^j-DW(F^j)\|_{p'}|B_j|^{1/p}\\
 &\quad\le\left(h\sum_{j=1}^N
     \|S_{\mathrm{av}}^j-DW(F^j)\|_{p'}^{p'}\right)^{1/p'}
     \left(h\sum_{j=1}^N|B_j|\right)^{1/p}\\
 &\quad\le C\left(\frac1M+\frac{h^{1/p}}{\eta}\right).
\end{aligned}
\]
Combining the two estimates and letting $h\to 0$ with $M$
and $\eta$ fixed, we find
\[
 \limsup_{h\to 0}h\sum_{j=1}^N
 \|S_{\mathrm{av}}^j-DW(F^j)\|_1
 \le T\omega_M(\eta)+\frac{C}{M}.
\]
Letting first $\eta\to 0$ and then $M\to\infty$ proves
\eqref{eq:nodal-average}.
On the remaining sets, H\"older's inequality and \eqref{eq:nodal-stress} give
\[
\begin{aligned}
 h\sum_{j=1}^N\int_{B_j}|S_{\mathrm{av}}^j-DW(F^j)|\dx
 &\le \left(h\sum_{j=1}^N\|S_{\mathrm{av}}^j-DW(F^j)\|_{p'}^{p'}\right)^{1/p'}
       \left(h\sum_{j=1}^N |B_j|\right)^{1/p}\\
 &\le C\left(M^{-1}+h^{1/p}/\eta\right).
\end{aligned}
\]
First let $\eta\to 0$ for fixed $M$ and then let $M\to\infty$.

For the penalty, $(p-1)p'=p$ gives
\[
\begin{aligned}
 \left(h\sum_{j=1}^N\|DP(F^j-F^{j-1})\|_{p'}^{p'}\right)^{1/p'}
       =\beta\left(h\sum_{j=1}^N\|F^j-F^{j-1}\|_p^p\right)^{1/p'} .
\end{aligned}
\]
Estimate \eqref{eq:unif} gives \eqref{eq:nodal-penalty}.
\end{proof}

\begin{remark}
It is worth pointing out that the discrete estimates obtained
above rely only on the kinematic constraint and the bound
\[
 (1+\|v^j\|_X)\|R^j\|_{X^*}\le h^2.
\]
In particular, the approximate minimality condition
\[
 \mathcal J_j(v^j,F^j)\le m_j+h^2
\]
has not been used so far. Its role is to restrict the choice
of approximate critical points of the incremental functional.
We shall return to this point in Section \ref{sec:gap}.
\end{remark}

\section{Proof of Theorem \ref{thm:main}}\label{sec:proof-main}

\begin{proof}[Proof of Theorem \ref{thm:main}]
Fix $N\in\Nz$. By Proposition \eqref{prop:ekeland} we construct a sequence $(v^j,F^j)_{j}$ with $0<j<hT=N$ satisfying \eqref{eq:select}, where $h>0$ is the step of a time discretization of the interval $[0,T]$. 

\medskip
\noindent\emph{Step 1. Time interpolation.}
For $t\in I_j:=(t_{j-1},t_j]$, set $\theta=(t-t_{j-1})/h$ and define the piecewise constant and  piecewise linear interpolants by
\begin{equation}\label{eq:interpolation}
 z_h(t)=z^j,\qquad z_h^-(t)=z^{j-1},\quad\text{and}\quad
 \haz{z}_h(t)=(1-\theta)z^{j-1}+\theta z^j,
\end{equation}
where at $t=0$ all three interpolants equal to $z^0$. For $S^j,S_{\mathrm{av}}^j,R^j$ and $D^j$, take the piecewise constant interpolant with value at the right endpoint.

Let $Y_h=\haz{y}_h$. For $t\in I_j$ since $y^j-y^{j-1}=hv^j$ we get
\begin{equation}\label{eq:Yh}
 Y_h(t)=y^{j-1}+(t-t_{j-1})v^j
       =y^0+\int_0^t v_h(s)\,\d s .
\end{equation}
The constraint $F^j-F^{j-1}=h\nabla v^j$ implies that
\begin{equation}\label{eq:compatible}
 \nabla Y_h=\haz{F}_h,\qquad \partial_tY_h=v_h,\quad\text{and}\quad
 \partial_t\haz{F}_h=\nabla v_h .
\end{equation}
We then consider
\[
u_h=(v_h,F_h),\qquad u_h^-=(v_h^-F_h^-),\qquad \haz{u}_h=(\haz{v}_h,\haz{F}_h),\quad\text{and}\quad \tilde u_h=(v_h,\haz{F}_h).
\]
Observe that $\tilde u_h=(\partial_tY_h,\nabla Y_h)$ and
\[
E^j=\int_\Omega e(u_h(t))\dx,\quad t\in I_j.
\]
Using \eqref{eq:unif}, \eqref{eq:nodal-motion} and \eqref{eq:compatible} we infer that
\begin{equation}\label{eq:interpolant-bounds}
\begin{gathered}
 \|F_h\|_{L^\infty(0,T;L^p)}+\|F_h^-\|_{L^\infty(0,T;L^p)}
     +\|\haz{F}_h\|_{L^\infty(0,T;L^p)}\le C,\\
 \|v_h\|_{L^\infty(0,T;L^2)}+\|v_h^-\|_{L^\infty(0,T;L^2)}
     +\|\haz{v}_h\|_{L^\infty(0,T;L^2)}\le C,\\
 \|Y_h\|_{L^\infty(0,T;X)}+\|\partial_t Y_h\|_{L^\infty(0,T;L^2)}\le C .
\end{gathered}
\end{equation}
On $(t_{j-1},t_j)$ the affine interpolants satisfy
\[
 \partial_t\haz{F}_h=\frac{F^j-F^{j-1}}h,\qquad
 \partial_t\haz{v}_h=\frac{v^j-v^{j-1}}h=\dv S_h+\frac{R_h}{h}.
\]
In addition, combining \eqref{eq:disc-eq} and \eqref{eq:nodal-stress} we take
\begin{equation}\label{eq:interpolant-derivatives}
\begin{gathered}
 \|S_h\|_{L^\infty(0,T;L^{p'})}
 +\|\partial_t\haz{v}_h\|_{L^\infty(0,T;X^*)}
 +\|\partial_t\nabla Y_h\|_{L^\infty(0,T;H^{-1})}\le C,\\
 \|R_h/h\|_{L^\infty(0,T;X^*)}\le h .
\end{gathered}
\end{equation}

\medskip
\noindent\emph{Step 2. Comparison of the interpolants.}
Take $a\in\{2,p\}$. Then,
\[
 \haz{z}_h-z_h=-(1-\theta)(z^j-z^{j-1}),\qquad
 \haz{z}_h-z_h^-=\theta(z^j-z^{j-1}),
\]
and since $\int_0^1(1-\theta)^a\,\d\theta=1/(a+1)$, we obtain
\begin{equation}\label{eq:affine-comparison}
\begin{aligned}
 \int_{I_j}\|\haz{z}_h-z_h\|_a^a\dt
 &=\int_{I_j}\|\haz{z}_h-z_h^-\|_a^a\dt
 =\frac{h}{a+1}\|z^j-z^{j-1}\|_a^a,\\
 \int_{I_j}\|z_h-z_h^-\|_a^a\dt
 &=h\|z^j-z^{j-1}\|_a^a .
\end{aligned}
\end{equation}
Applying \eqref{eq:affine-comparison} to $F^j$  and to
$v^j$, summing over $j$ and using \eqref{eq:unif}, we obtain
\begin{equation}\label{eq:consist}
\begin{aligned}
 &\|F_h-F_h^-\|_{L^p(Q_T)}^p
       +\|v_h-v_h^-\|_{L^2(Q_T)}^2\\
 &\quad=h\sum_{j=1}^N\Big(\|F^j-F^{j-1}\|_p^p
       +\|v^j-v^{j-1}\|_2^2\Big)\le Ch .
\end{aligned}
\end{equation}
The same bound holds for all the interpolants defined above. Thus each of $u_h^-$, $\haz{u}_h$ and $\tilde u_h$ differs from $u_h$ by a quantity tending to zero in measure, and so they all generate the same Young measure.

For the energy comparison, observe that both $F_h^-(t)$
and $\haz{F}_h(t)$ lie on the segment joining $F^{j-1}$ to $F^j$.
Then, the fundamental theorem of calculus and \textup{(W\ref{W3})} give
\[
\begin{aligned}
 |W(F_h^-)-W(F_h)|+|W(\haz{F}_h)-W(F_h)|&\le 2|F^j-F^{j-1}|
       \int_0^1|DW(F^{j-1}+s(F^j-F^{j-1}))|\,\d s\\
 &\le C\big(1+|F^{j-1}|^{p-1}+|F^j|^{p-1}\big)|F^j-F^{j-1}|.
\end{aligned}
\]
Similarly, for the kinetic energy,
\[
 \big||v_h^-|^2-|v_h|^2\big|+\big||\haz{v}_h|^2-|v_h|^2\big|
 \le C\big(|v^{j-1}|+|v^j|\big)|v^j-v^{j-1}|.
\]
We now integrate over $Q_T$, and using
\eqref{eq:interpolant-bounds} and \eqref{eq:consist} we deduce that 
\begin{equation}\label{eq:consist-energy}
\begin{aligned}
 \|e(u_h^-)-e(u_h)\|_{L^1(Q_T)}&
       +\|e(\haz{u}_h)-e(u_h)\|_{L^1(Q_T)}+\|e(\tilde u_h)-e(u_h)\|_{L^1(Q_T)}\\
 &\le C\big(\|F_h-F_h^-\|_{L^p(Q_T)}
                   +\|v_h-v_h^-\|_{L^2(Q_T)}\big)
 \le C(h^{1/p}+h^{1/2}).
\end{aligned}
\end{equation}
Thus the four energy densities have the same limits as measures
on $[0,T]\times\Omega$.

\medskip
\noindent\emph{Step 3. The Young measure and the corresponding motion.}
We can now apply the fundamental theorem for Young measures \cite{Bal89} to the sequence
\[
 (\partial_tY_h,\nabla Y_h)=(v_h,\haz{F}_h)
\]
to obtain, up to a subsequence, a Young measure
$\nu=(\nu_{t,x})_{(t,x)\in Q_T}$ satisfying
\[
 \esssup_{t\in(0,T)}
 \int_\Omega\langle\nu_{t,x},|\lambda|^p+|\xi|^2\rangle\dx
 \leq C.
\]
The estimates of Step 2 imply that the differences
between any two of the sequences
\[
 (v_h,F_h),\quad (v_h^-,F_h^-),\quad
 (\haz{v}_h,\haz{F}_h),\quad\text{and}\quad (v_h,\haz{F}_h),
\]
converge strongly to zero in $L^2(Q_T)$, and so all four
sequences generate the same Young measure $\nu$. In particular,
\begin{equation}\label{eq:common-barycentres}
\begin{aligned}
 F_h,\ F_h^-,\ \haz{F}_h
 &\overset{*}{\weak}\ove{F}=\langle\nu,\lambda\rangle
 &&\text{in }L^\infty(0,T;L^p),\\[4pt]
 v_h,\ v_h^-,\ \haz{v}_h
 &\overset{*}{\weak}\ove{v}=\langle\nu,\xi\rangle
 &&\text{in }L^\infty(0,T;L^2).
\end{aligned}
\end{equation}
By \eqref{eq:Yh} and \eqref{eq:unif}
\[\|Y_h(t)-Y_h(s)\|_2\le C|t-s|.
\]
Since $X\Subset L^2$ and \eqref{eq:nodal-motion}, the Arzel\`a--Ascoli theorem gives that
\[
 Y_h\longrightarrow y\quad\text{in }C([0,T];L^2),\qquad\text{with}\quad y(0)=y^0.
\]
Passing to the limit in \eqref{eq:compatible}, \eqref{eq:common-barycentres} implies
\[
 \nabla y=\ove{F},\qquad \partial_t y=\ove{v},\qquad
 y\in L^\infty(0,T;X)\cap W^{1,\infty}(0,T;L^2).
\]

\medskip
\noindent\emph{Step 4. The limit of the stresses.}
For $S_h=S_{\mathrm{av},h}+DP(F_h-F_h^-)$, estimates \eqref{eq:nodal-average} and \eqref{eq:nodal-penalty} give
\begin{equation}\label{eq:stress-comparison}
\begin{aligned}
 \|S_{\mathrm{av},h}-DW(F_h)\|_{L^1(Q_T)}
 &=h\sum_{j=1}^N\|S_{\mathrm{av}}^j-DW(F^j)\|_1\longrightarrow0,\\
 \|DP(F_h-F_h^-)\|_{L^{p'}(Q_T)}^{p'}
 &=h\sum_{j=1}^N\|DP(F^j-F^{j-1})\|_{p'}^{p'}
 \le Ch.
\end{aligned}
\end{equation}
Hence $S_h-DW(F_h)\to0$ in $L^1(Q_T)$. The latter estimates together with the uniform bound \eqref{eq:interpolant-derivatives} allow us to conclude that
\begin{equation}\label{eq:limit-stress}
 S_h\overset{*}{\weak}\ove{DW}=\langle\nu,DW(\lambda)\rangle,
 \quad\text{in }L^\infty(0,T;L^{p'}).
\end{equation}

\medskip
\noindent\emph{Step 6. Linear momentum equation.}
Let $\Phi$ and $\phi$ as in Definition \ref{def:dmv}\textup{(3)}. Testing $\partial_t\haz{F}_h=\nabla v_h$ against $\Phi$ and integrating in time and space we infer that
\[
\int_{Q_T}\big(\haz{F}_h:\partial_t\Phi-v_h\cdot\dv\Phi\big)\dx\dt+\int_\Omega F^0:\Phi(0)\dx=0.
\]
Then, \eqref{eq:common-barycentres} yields \eqref{eq:dmv-kin}.

For the second equation set $\phi^j=h^{-1}\int_{I_j}\phi(t)\dt$. By \eqref{eq:A8},
\[
 \begin{aligned}
 \int_{I_j}\!\!\int_\Omega
  \big(\partial_t\haz{v}_h\cdot\phi+S_h:\nabla\phi\big)\dx\dt
 =\int_\Omega\big[(v^j-v^{j-1})\cdot\phi^j+hS^j:\nabla\phi^j\big]\dx=R^j(\phi^j).
 \end{aligned}
\]
Summing over $j$, integrating by parts and using
$\haz{v}_h(0)=v^0$, we find
\[
 \int_{Q_T}\big(\haz{v}_h\cdot\partial_t\phi-S_h:\nabla\phi\big)\dx\dt
 +\int_\Omega v^0\cdot\phi(0)\dx
 =-\sum_{j=1}^N R^j(\phi^j).
\]
For the term in the RHS \eqref{eq:A8} gives,
\[
 \sum_{j=1}^N|R^j(\phi^j)|
 \le h^2\sum_{j=1}^N\|\phi^j\|_X
 \le h\int_0^T\|\phi(t)\|_X\dt\longrightarrow0.
\]
Passing to the limit by \eqref{eq:common-barycentres} and
\eqref{eq:limit-stress}, we conclude \eqref{eq:dmv-mom}.

\medskip
\noindent\emph{Step 7. Energy inequality.}
The upper bound of the total energy $e$ and \eqref{eq:unif}, show that the sequence
$e(v_h,F_h)\dx\dt$ is uniformly bounded in
$\mathcal M([0,T]\times\Omega)$. Hence, up to a further subsequence,
\[
 e(v_h,F_h)\dx\dt\overset{*}{\weak}
 \langle\nu,e\rangle\dx\dt+\gamma,
\]
with $\gamma\ge0$. Note that, by \eqref{eq:consist-energy}, the measures
$e(\partial_tY_h,\nabla Y_h)\dx\dt$ have the same limit. Let $\chi\in C^1_c([0,T))$ be nonnegative. Since $\chi(T)=0$, summation by parts gives
\[
\begin{aligned}
 E_0\chi(0)+\int_{Q_T}\chi'(t)e(v_h,F_h)\dx\dt&=E_0\chi(0)+\sum_{j=1}^N E^j
             \big(\chi(t_j)-\chi(t_{j-1})\big)\\
 &=\sum_{j=1}^N\chi(t_{j-1})(E^{j-1}-E^j)\\
 &=\sum_{j=1}^N\chi(t_{j-1})\left(\int_\Omega D^j\dx-r_j\right)\ge -Th\|\chi\|_\infty,
\end{aligned}
\]
where we used \eqref{eq:energy-step}, $D^j\ge0$ and $|r_j|\le h^2$.
Sending $h\to 0$, we finally obtain
\[
 E_0\chi(0)
 +\int_{Q_T}\chi'(t)\langle\nu_{t,x},e\rangle\dx\dt
 +\int_{[0,T]\times\Omega}\chi'(t)\,\d\gamma(t,x)\ge0 ,
\]
which completes the proof.
\end{proof}

\begin{remark}[Initial values]
The limiting velocity and deformation gradient attain weakly the initial data, i.e.
\[
  \ove{F}(t)\rightharpoonup F^0 \quad\text{in }L^p,\quad\text{and}\quad
  \ove{v}(t)\rightharpoonup v^0 \quad\text{in }L^2,
\]
as $t\to 0$. Indeed, for $\Phi\in C^\infty_{\mathrm{per}}(\Omega;\R^{d\times d})$ and
$\phi\in C^\infty_{\mathrm{per}}(\Omega;\Rd)$  equations \eqref{eq:dmv-kin} and
\eqref{eq:dmv-mom} read
\[
\begin{aligned}
  \int_\Omega \bigl(\ove{F}(t)-F^0\bigr):\Phi\dx
  &=-\int_0^t\!\int_\Omega \ove{v}(s)\cdot\dv\Phi\dx\,ds,\\
  \int_\Omega \bigl(\ove{v}(t)-v^0\bigr)\cdot\phi\dx
  &=-\int_0^t\!\int_\Omega
    \langle\nu_{s,x},DW(\lambda)\rangle:\nabla\phi\dx\,ds,
\end{aligned}
\]
for almost every $t$. By \eqref{eq:common-barycentres} and \eqref{eq:limit-stress},
$\ove{v}\in L^\infty(0,T;L^2)$ and $\langle\nu,DW(\lambda)\rangle\in L^\infty(0,T;L^{p'})$ and so the integrals on the RHS vanish at $t=0$. Therefore, the corresponding barycentres admit weakly convergent representatives which satisfy the desired inital values. 
\end{remark}

\begin{remark}[Choice of the penalty]
For fixed $\beta>0$, the penalty stress
tends to zero, although the contribution on the energy estimate survives. If we instead add $\frac{\alpha}{2}|Z|^2$ with $\alpha=\varepsilon/h$
and $\varepsilon>0$ fixed, the quadratic term gives
\[
  \frac{\varepsilon}{h}(F^j-F^{j-1})=\varepsilon\nabla v^j,
  \quad\text{and}\quad
  \sum_{j=1}^N\frac{\varepsilon}{h}\|F^j-F^{j-1}\|_2^2
  =\varepsilon h\sum_{j=1}^N\|\nabla v^j\|_2^2,
\]
which correspond to the Kelvin--Voigt model, see Section \ref{sec:viscous} for the respective analysis.

For the existence proof, one may take $\beta_h>0$ such that
$\beta_h\to0$ and $h/\beta_h\to0$. The discrete energy estimate
then yields
\[
  \|F_h-F_h^-\|_{L^p(Q_T)}^p
  =h\sum_{j=1}^N\|F^j-F^{j-1}\|_p^p
  \le C\frac{h}{\beta_h}\to 0.
\]
The latter estimate is the one used to compare the limits of the different interpolants which in turn generate the same Young measure. Hence, the $p$-term can be chosen so that it vanishes in the limit, while it also provides additional information for the support of the measure $\nu$, see Subsection \ref{sec:selectionYM}.

The combination of a quadratic and a $p$-term in the penalty is also considered in Section \ref{sec:viscous}. The latter setting arises naturally in quasiconvex elastodynamics, see \cite{KS19}. Indeed, for $W$ strongly quasiconvex with constant $c_0>0$, we have that
\[
\begin{aligned}
  \int_\Omega \Psi(A+\nabla\varphi;A)\dx
  &=\int_0^1\frac{1}{s}\int_\Omega
    \bigl[W(A+s\nabla\varphi)-W(A)\bigr]\dx\,ds \\
  &\ge c_0\int_\Omega
    \left(\frac12|\nabla\varphi|^2
          +\frac1p|\nabla\varphi|^p\right)\dx,
\end{aligned}
\]
for all smooth periodic variations $\phi$. The calculation above motivates such a penalty. Since the work of the averaged stress gives exactly the change in stored energy, the mixed penalty compensates the lack of coercivity and controls the strain increment $F^j-F^{j-1}$ in the discrete energy balance.
\end{remark}


\subsection{Selection property of the generated Young measure}
\label{sec:selectionYM}

As discussed above, the second control in \eqref{eq:select} has been used to infer the discrete estimates, Theorem \ref{thm:main}. Here, we investigate the contribution of the almost minimality property, presented in the same result, in the behaviour of the Young measure solution. In particular, we prove that our scheme excludes deformation gradients that violate the Legendre--Hadamard condition.

 To this goal, set
\begin{equation}\label{eq:micro-stable-set}
 \mathcal S_{\mathrm{av}}
 :=\left\{ A\in\R^{d\times d}\ \Big|\,\
 \begin{aligned}
 \int_\Omega \Psi(A+\nabla\varphi(z);A)\,\d z\geq 0,\quad\forall\varphi\in W^{1,p}_0(\Omega;\Rd)
 \end{aligned}
 \right\}.
\end{equation}
Observe that
\[
A\in\mathcal S_{\mathrm{av}} \Longleftrightarrow F\mapsto\Psi(F;A)\,\,\,\text{quasiconvex at}\,\,A.
\]

\begin{proposition}\label{prop:micro-stability}
Assume \textup{(W\ref{W2})}, \textup{(W\ref{W3})} and set
\begin{equation}\label{eq:micro-penalty}
 P_h(Z)=\frac{\beta_h}{p}|Z|^p,\,\,\text{with}\,\,
 \beta_h>0,\,\,\,\, \beta_h\to0,\,\,\text{and}\,\, \frac{h}{\beta_h}\to 0. 
\end{equation}
For each $h=T/N$, let $(v^j,F^j)\in\mathcal A_j$ the sequence of the discrete almost minimisers constructed in Proposition \ref{prop:ekeland}. Then, every Young measure $\nu$ generated by the corresponding sequence
$(\partial_tY_h,\nabla Y_h)=(v_h,\haz{F}_h)$ satisfies
\begin{equation}\label{eq:micro-support}
 \operatorname{supp}\nu_{t,x}
 \subseteq \Rd\times \mathcal S_{\mathrm{av}},
 \quad\text{for a.e.}\,\,\,(t,x)\in Q_T .
\end{equation}
In particular, the dissipative measure-valued solution
of Theorem \ref{thm:main} with the penalty \eqref{eq:micro-penalty} satisfy
\eqref{eq:micro-support}. In addition, for a.e. $(t,x)\in Q_T$ it holds
\begin{equation}\label{eq:micro-rank-one}
 \lambda\in S_{\mathrm{av}}\,\Longrightarrow\,\int_0^1
 \frac{W(\lambda+s\,a\otimes n)-W(\lambda)}{s}\,\d s
 \geq DW(\lambda):(a\otimes n),
 \,\,\,\text{for all }a,n\in\Rd.
\end{equation}
\end{proposition}

\begin{proof}
For the generation of the Young measure, we may repeat the arguments in the proof of Theorem \ref{thm:main}, with the only difference arising in the choice of the coefficient of the penalty \eqref{eq:micro-penalty}. In particular, Proposition \ref{prop:ekeland} provide us with a sequence $(v^j,F^j)_j$ satisfying \eqref{eq:select}.
Summing the discrete energy identity \eqref{eq:energy-step} over $j$, we obtain that
\begin{equation}\label{eq:micro-uniform}
\begin{aligned}
 \max_{0\leq j\leq N}
 \big(\|v^j\|_2^2+\|F^j\|_p^p\big)+\sum_{j=1}^N\big(
 \|v^j-v^{j-1}\|_2^2
 +\beta_h\|F^j-F^{j-1}\|_p^p\big)\lesssim 1,
\end{aligned}
\end{equation}
and so, 
\begin{equation}\label{eq:micro-increments}
 \|F_h-F_h^-\|_{L^p(Q_T)}^p
 =h\sum_{j=1}^N\|F^j-F^{j-1}\|_p^p
 \lesssim \frac{h}{\beta_h}\to 0.
\end{equation}
The latter estimate is enough to prove the convergence of the time increments of the different interpolants and their corresponding energy densities as in Step 2 of Theorem \ref{thm:main}. In addition,
\[
 \|DP_h(F_h-F_h^-)\|_{L^{p'}(Q_T)}
 =\beta_h\|F_h-F_h^-\|_{L^p(Q_T)}^{p-1}
 \longrightarrow0,
\]
while the combination of \eqref{eq:micro-increments} with the argument in Lemma \ref{lem:nodal-stress} proves \eqref{eq:nodal-average}. Embedding the above estimates in the proof of Theorem \ref{thm:main}, we construct the sequence $(\partial_tY_h,\nabla Y_h)$ which generates a Young measure $\nu$, where $(y,\nu,\gamma)$ is a dissipative measure-valued solution in the sense of
Definition \ref{def:dmv}.

\medskip
\noindent\emph{Step 2. Approximate minimality and relaxation gap.}
Define the auxiliary functional
\[
 \widetilde W_h(F;A):=\Psi(F;A)+\frac{\beta_h}{p}|F-A|^p,
\]
 and let $Q_F\widetilde W_h$ its quasiconvex envelope given by
\[
 Q_F\widetilde W_h(F;A)
 =\inf_{\varphi\in W^{1,p}_0(\Omega;\Rd)}
 \int_\Omega\widetilde W_h(F+\nabla\varphi(z);A)\,\d z .
\]

Fix $h>0$ and $j$. By standard relaxation methods \cite{Dac08}, we infer that
\begin{equation}\label{eq:micro-relaxed-inf}
 m_j=\inf_{(v,F)\in\mathcal A_j}
 \int_\Omega\left[
 \frac12|v-v^{j-1}|^2+Q_F\widetilde W_h(F;F^{j-1})
 \right]\dx,
\end{equation}
where $m_j$ is the infimum defined in \eqref{eq:discrete minimisation}. The first estimate in Proposition \ref{prop:ekeland} says that
\[
\begin{aligned}
 \mathcal J_j(v^j,F^j)
 \leq m_j+h^2\leq\int_\Omega\left[
 \frac12|v^j-v^{j-1}|^2+Q_F\widetilde W_h(F^j;F^{j-1})
 \right]\dx+h^2,
\end{aligned}
\]
which in turns implies
\begin{equation}\label{eq:micro-gap}
 0\leq\int_\Omega\big[
 \widetilde W_h(F^j;F^{j-1})-Q_F\widetilde W_h(F^j;F^{j-1})
 \big]\dx\leq h^2 .
\end{equation}

\medskip
\noindent\emph{Step 3. Support inclusion.}
Denote the relaxation gap by
\[
 G(F,A,h):=\widetilde W_h(F;A)-Q_F\widetilde W_h(F;A)\ge 0.
\]
It is not hard to check that $G$ is lower semicontinuous in $(F,A,h)$. By Step 1, we know that $F_h-\haz{F}_h$ and $F_h^- -\haz{F}_h$ tend to zero in
$L^p(Q_T)$, while multiplying \eqref{eq:micro-gap} by $h$ and summing over $j$, we infer that
\[
\int_{Q_T}G(F_h,F_h^-,h)\dx\dt\leq Th^2.
\]
Hence, possibly up to a non relabeled subsequence, we have that
\[
\begin{aligned} 0\leq\int_{Q_T}\langle\nu_{t,x},G(\lambda,\lambda,0)\rangle\dx\dt\leq\liminf_{h\to0}\int_{Q_T}G(F_h,F_h^-,h)\dx\dt
 \leq\lim_{h\to0}Th^2=0 .
\end{aligned}
\]
Since $\Psi(\lambda;\lambda)=0$, the relaxation formula gives
\begin{equation}\label{eq:micro-cell}
 G(\lambda,\lambda,0)=0
 \,\,\Longleftrightarrow\,\,
 \lambda\in\mathcal S_{\mathrm{av}} .
\end{equation}
Hence, for a.e. $(t,x)\in Q_T$, the support of the measure $\nu_{t,x}$ leaves inside the closed set $\Rd\times \mathcal S_{\mathrm{av}}$. This proves \eqref{eq:micro-support}.

\medskip
\noindent\emph{Step 4. Rank-one stability.}
Let $\lambda\in\mathcal S_{\mathrm{av}}$.
For $a,n\in\Rd$ and $\theta>0$, we have that
\[
 \lambda=\frac{\theta}{1+\theta}(\lambda+a\otimes n)
 +\frac{1}{1+\theta}(\lambda-\theta a\otimes n).
\]
Using the rank--one convexity of $Q_F\Psi(\cdot;\lambda)$, we infer that
\[
\begin{aligned}
 0=Q_F\Psi(\lambda;\lambda)
 &\leq \frac{\theta}{1+\theta}
 Q_F\Psi(\lambda+a\otimes n;\lambda)
 +\frac{1}{1+\theta}
 Q_F\Psi(\lambda-\theta a\otimes n;\lambda)\\
 &\leq \frac{\theta}{1+\theta}
 \Psi(\lambda+a\otimes n;\lambda)
 +\frac{1}{1+\theta}
 \Psi(\lambda-\theta a\otimes n;\lambda).
\end{aligned}
\]
{\color{black}
Since $\Psi(\lambda;\lambda)=0$, we deduce that
\[
 \Psi(\lambda+a\otimes n;\lambda)
 \geq-\frac{\Psi(\lambda-\theta a\otimes n;\lambda)
 -\Psi(\lambda;\lambda)}{\theta},
\]
and letting $\theta\to0$ we obtain that
\[
 \Psi(\lambda+a\otimes n;\lambda)
 \geq D_F\Psi(\lambda;\lambda):a\otimes n
 =DW(\lambda):a\otimes n,
\]
which proves \eqref{eq:micro-rank-one}.
}
\end{proof}

\vspace{0.3cm}

\begin{remark}
It is not hard to check that if additionally $W\in C^2(\mathbb{R}^{d\times d})$, \eqref{eq:micro-rank-one} implies the
Legendre--Hadamard condition. Indeed,  replacing $a\otimes n$ by $\tau a\otimes n$ in \eqref{eq:micro-rank-one}, we get that
\[
 0\leq \Psi(\lambda+\tau a\otimes n;\lambda)-\tau DW(\lambda):a\otimes n
 =\frac{\tau^2}{4}D^2W(\lambda)[a\otimes n,a\otimes n]+o(\tau^2),
\]
and so, dividing by $\tau^2$ and letting $\tau\to 0$, we infer that
\[
 D^2W(\lambda)[a\otimes n,a\otimes n]\geq0,
 \,\,\,\text{for all }a,n\in\Rd.
\]
\end{remark}

\vspace{0.5cm}

The relation \eqref{eq:micro-rank-one} provides a rank-one-based stability condition. Indeed, it can be equivalently writen as
\[
 \int_0^1\frac{W(\lambda+sa\otimes n\,|\,\lambda)}{s}\,\d s
 \geq 0.
\]
Hence, the weighted average of the energy along every rank--one segment must remain nonnegative even if the relative energy attains negative values.

The comparison of condition \eqref{eq:micro-rank-one} with quasiconvexity tell us that
\begin{equation}\label{eq:stability-inclusions}
 \{A\in\R^{d\times d}:\,W(A)=QW(A)\}
 \subseteq\mathcal S_{\mathrm{av}}
 \subseteq\mathcal S_{\mathrm{LH}},
\end{equation}
where $\mathcal S_{\mathrm{LH}}$ denotes the set all matrices satisfying the Legendre--Hadamard condition. Indeed, the second inclusion follows from the previous remark, while for the first, let $W(A)=QW(A)$ to infer that
\[
 \int_\Omega\big[W(A+s\nabla\varphi)-W(A)\big]\dx\geq 0,
\]
for all $\varphi\in W^{1,p}_0(\Omega;\Rd)$ and $s\in(0,1)$. Finally, division by $s$ and integration over $(0,1)$ gives
\[
 \int_\Omega\Psi(A+\nabla\varphi;A)\dx
 =\int_0^1\frac{1}{s}\int_\Omega
 \big[W(A+s\nabla\varphi)-W(A)\big]\dx\,\d s
 \geq0\,\Longrightarrow A\in\mathcal S_{\mathrm{av}}.
\]


\section{The energy gap and the initial trace}\label{sec:gap}

Theorem \ref{thm:main} shows that the barycentres of the Young
measure in our dissipative solution attain the prescribed initial data. Does however the energy also attain its initial value? The difficulty lies in the stored energy. Indeed, a sequence of deformation gradients may converge weakly to $F^0$ and yet have less energy than $F^0$. So, in the absence of quasiconvexity assumptions on $W$, gradient oscillations can lower the averaged stored energy even if the deformation remains arbitrarily close to $y^0$.

To estimate this gap we compare the energy of the initial
deformation with its relaxed energy. Denote by $QW$ the quasiconvex envelope of $W$, where
\[
 QW(A)=\inf_{\varphi\in W^{1,p}_0(\Omega;\Rd)}
       \int_\Omega W(A+\nabla\varphi)\dx ,
\]
see \cite[Section 6.3]{Dac08}. Under \textup{(W\ref{W1})}--\textup{(W\ref{W3})}, $QW$ is continuous
and satisfies the same growth and coercivity as $W$. We set
\begin{equation}\label{eq:initial-gap}
 g(A):=W(A)-QW(A),\quad\text{and}\quad
 G_0:=\int_\Omega g(F^0)\dx .
\end{equation}
The reason for this decomposition is that since both the kinetic energy
and the integral of $QW$ are weakly lower semicontinuous, any loss at the initial time must come from $G_0$. In particular,
it suffices that $W(F^0(x))=QW(F^0(x))$ almost everywhere to
rule out such a loss. This holds, for instance, if $F^0$ leaves in the set of global minima of $W$, even when $W$ fails
to be quasiconvex.

The example at the end of this section shows that energy can be lost in the first time step. In addition, it reveals a further role for the penalty in \eqref{eq:penalty}. Although the penalty stress vanishes in the limit, the choice of its coefficient affects the first step.

Now, fix $\beta>0$ in \eqref{eq:penalty}. The discrete estimate below constitutes an important technical ingredient for the proof of Proposition \ref{prop:trace}.
\begin{proposition}\label{prop:upper}
Under the hypotheses of Theorem \ref{thm:main}, let the discrete
solutions satisfy \eqref{eq:select}. For $h_k>0,\,\,k\in\mathbb{N}$, take indices $1\le j_k\le T/h_k$ such that
$j_kh_k\to0$. Then, it holds that
\begin{equation}\label{eq:upper-disc}
 \limsup_{k\to\infty}\left(
 \sum_{i=1}^{j_k}\int_\Omega D^i\dx
 +\tfrac12\|v^{j_k}-v^0\|_2^2
 +\int_\Omega g(F^{j_k})\dx\right)\le G_0 .
\end{equation}
\end{proposition}

\begin{proof}
We suppress the dependence of the discrete solutions on $h_k$.
By \eqref{eq:unif}, \eqref{eq:nodal-motion} and the discrete
equations,
\[
 \|y^{j_k}-y^0\|_2\le h_k\sum_{i=1}^{j_k}\|v^i\|_2\lesssim j_kh_k,
 \quad\text{and}\quad
 \|v^{j_k}-v^0\|_{X^*}\lesssim j_kh_k,
\]
where the second estimate follows by summing
\eqref{eq:disc-eq} and \eqref{eq:nodal-stress}. Hence
\[
 y^{j_k}\weak y^0\quad\text{in }X,\quad\text{and}\quad
 v^{j_k}\weak v^0\quad\text{in }L^2 .
\]
Since $F^{j_k}=\nabla y^{j_k}$, quasiconvexity of $QW$ gives
\begin{equation}\label{eq:gap-lsc}
 \int_\Omega QW(F^0)\dx
 \le\liminf_{k\to\infty}\int_\Omega QW(F^{j_k})\dx .
\end{equation}

Taking $W=QW+g$ in the energy balance, from \eqref{eq:energy-sum} we obtain
\begin{equation}\label{eq:gap-identity}
\begin{aligned}
 &\sum_{i=1}^j\int_\Omega D^i\dx
   +\tfrac12\|v^j-v^0\|_2^2+\int_\Omega g(F^j)\dx\\
 &\qquad=G_0+\int_\Omega\big(QW(F^0)-QW(F^j)\big)\dx
       -\int_\Omega v^0\cdot(v^j-v^0)\dx+\sum_{i=1}^j r_i .
\end{aligned}
\end{equation}
For $j=j_k$, the last two terms tend to zero by the weak
convergence of $v^{j_k}$ and the bound
$\sum_{i=1}^{j_k}|r_i|\le j_kh_k^2$. Taking the $\rm{limsup}$
and using \eqref{eq:gap-lsc} yields \eqref{eq:upper-disc}.
\end{proof}

\subsection{The initial trace of the dmv solution}

Let $(y,\nu,\gamma)$ be a measure-valued solution in the sense of
Definition \ref{def:dmv}. The energy bound on the generating
sequence gives $\gamma(I\times\Omega)\lesssim |I|$ for every $I\subset[0,T]$. Write $\gamma_t(\Omega)$ for the
density of this measure in time, so that
$\gamma(I\times\Omega)=\int_I\gamma_t(\Omega)\dt$. The total
mechanical energy in Definition \ref{def:dmv}\textup{(4)} is then
\begin{equation}\label{eq:gap-total}
 E(t)=\int_\Omega\la\nu_{t,x},e\ra\dx+\gamma_t(\Omega),
 \qquad\text{for almost every }t\in(0,T).
\end{equation}
By Definition \ref{def:dmv}\textup{(2)}, $E$ is the weak-$*$ limit in $L^\infty(0,T)$ of the total energies evaluated at the generating sequence.

To compare $E$ with the prescribed initial energy, set $E(t)=E_0$
for $t<0$. For every nonnegative $\chi\in C_c^1(-\infty,T)$,
the energy inequality says
\[
 \int_{-\infty}^T E(t)\chi'(t)\dt
 =E_0\chi(0)+\int_0^T E(t)\chi'(t)\dt\ge0 .
\]
Hence, $E$ has nonpositive distributional derivative which in turn allows us to choose a
right-continuous, nonincreasing representative of $E$, still denoted by $E$,  without affecting our energy inequality. We then infer that
\[
 E(0+)=\lim_{t\to 0}E(t)\le E_0 .
\]
The difference $E_0-E(0+)$ is the energy gap at the initial time. In particular, the concentration of energy does not by itself constitute a loss.

\begin{proposition}\label{prop:trace}
Assume \textup{(W\ref{W1})}--\textup{(W\ref{W3})}.
Every solution in the sense of Definition \ref{def:dmv} satisfies
\begin{equation}\label{eq:atom}
 0\le E_0-E(0+)\le G_0 .
\end{equation}
More precisely,
\begin{equation}\label{eq:trace}
\begin{aligned}
 &E_0-E(0+)
 +\limsup_{t\to 0}
 \int_\Omega\la\nu_{t,x},
       \tfrac12|\xi-v^0(x)|^2+g(\lambda)\ra\dx
 \le G_0 ,
\end{aligned}
\end{equation}
and whenever $G_0=0$, it holds that
\[
 E(t)\to E_0,\quad\text{and}\quad
 \ove v(t)\to v^0\quad\text{strongly in }L^2,
\]
as $t\to  0$.
\end{proposition}

\begin{proof}
Let $(Y_k)_k$ be the generating sequence in
Definition \ref{def:dmv}\textup{(2)}. We claim that for almost
every $t$,
\begin{equation}\label{eq:gap-relaxed}
 \int_\Omega QW(\ove F(t))\dx
 +\int_\Omega\la\nu_{t,x},\tfrac12|\xi|^2+g(\lambda)\ra\dx
 \le E(t).
\end{equation}
Indeed, the bounds in Definition \ref{def:dmv}\textup{(2)} allow the application of Arzelà--Ascoli on $Y_k$ to find that $Y_k\to z$ in $C([0,T];L^2)$ (up to a subsequence). The
fundamental theorem for Young measures gives that $\nabla z=\ove F$. Thus, for almost every
$t$, $Y_k(t)\weak z(t)$ in $X$, and by weak lower semicontinuity and Fatou's lemma we infer that 
\[
 \int_0^T\int_\Omega \alpha(t)QW(\ove F(t))\dx\dt
 \le\liminf_{k\to\infty}\int_0^T\int_\Omega \alpha(t)QW(\nabla Y_k(t))\dx\dt,
\]
where $\alpha\in C^\infty_c(0,T)$ is a nonnegative test function. For the remaining part of the energy, the fundamental theorem for Young measures gives
\[
\begin{aligned}
 \int_{Q_T}a(t)\la\nu_{t,x},\tfrac12|\xi|^2+g(\lambda)\ra\dx\dt\le\liminf_{k\to\infty}\int_{Q_T}
 a(t)\big(\tfrac12|\partial_tY_k|^2+g(\nabla Y_k)\big)\dx\dt .
\end{aligned}
\]
Adding the two inequalities and using \eqref{eq:gap-total}
proves the claim. 

Expanding the kinetic energy in \eqref{eq:gap-relaxed} and adding $E_0$, we find
\[
\begin{aligned}
 &E_0-E(t)+\int_\Omega\la\nu_{t,x},
             \tfrac12|\xi-v^0(x)|^2+g(\lambda)\ra\dx\\
 &\qquad\le G_0+\int_\Omega\big(QW(F^0)-QW(\ove F(t))\big)\dx
             -\int_\Omega v^0\cdot(\ove v(t)-v^0)\dx .
\end{aligned}
\]
Since $E(t)\to E(0+)$, by taking the $\limsup$ we prove \eqref{eq:trace}.

Take $G_0=0$ in \eqref{eq:trace}. Then, $E(0+)=E_0$, and 
by Jensen's inequality we infer that
\[
 \|\ove v(t)-v^0\|_2^2
 \le\int_\Omega\la\nu_{t,x},|\xi-v^0(x)|^2\ra\dx\to 0,
\]
for $t\to 0$. Hence $\ove v(t)\to v^0$ which proves the proposition.
\end{proof}

Thus, whenever there is no initial gap, i.e. $G_0=0$, the mean velocity approaches $v^0$
strongly in $L^2$. For the deformation gradient, \eqref{eq:trace} gives only that the
mean of $W-QW$ tends to zero, and hence the estimate alone does not provide strong convergence for the deformation gradients.

The following example reveals why the second condition of Proposition \ref{prop:ekeland} can cause an initial loss of energy even when the energy admits a stationary classical solution. When $W$ is quasiconvex, the initial relaxation gap $G_0$ vanishes, so $E(0+)=E_0$ and no energy is lost at the initial time.

\begin{example}\label{ex:quartic}
Let $p=4$ and take
\[
 W(F)=(1-|F|^2)^2,\qquad y^0=0,\quad\text{and}\quad v^0=0 .
\]
Then $F^0=\nabla y^0=0$ , and
\[
E_0=\int_{\Omega}\frac{1}{2}|v^0|^2+W(F^0)=\int_{\Omega}W(0)=1.
\]
Since $DW(F)=-4(1-|F|^2)F$ it is not hard to check that \textup{(W\ref{W1})}--\textup{(W\ref{W3})} are satisfied. In addition, $DW(0)=0$ and so $(v,F)=(0,0)$ solve \eqref{eq:system}, and the energy is 1 for all times. 

On the other hand, both $A_+:=e_1\otimes e_1$ and $A_-:=-e_1\otimes e_1$ have norm 1 and their difference is rank--one. Rank--one convexity of $QW$ then implies
\[
0\leq QW(0)=QW(\frac{1}{2}A_+ +\frac{1}{2}A_-)\leq \frac{1}{2}QW(A_+)+\frac{1}{2}QW(A_-)\leq \frac{1}{2}W(A_+)+\frac{1}{2}W(A_-)=0
\]
Consequently,
\[
G_0=\int_\Omega W(F^0)-QW(F^0)=1.
\]

Since $F=h\nabla v$, our averaged energy at the first step is given by
\[
 \Psi(F;0)=\int_0^1\frac{(1-t^2|F|^2)^2-1}{t}\,\d t
          =-|F|^2+\tfrac14|F|^4,
\]
and so
\[
 \mathcal J_1(v,F)=\tfrac12\|v\|_2^2
 +\int_\Omega\left[-|F|^2
                  +\frac{1+\beta}{4}|F|^4\right]\dx .
\]
Take now $s=2/(1+\beta)$ to infer that
\begin{equation}\label{eq:square}
 \mathcal J_1(v,F)+\frac{1+\beta}{4}s^2
 =\tfrac12\|v\|_2^2
  +\frac{1+\beta}{4}\int_\Omega\big(|F|^2-s\big)^2\dx .
\end{equation}
Fix $h$, and consider the periodic extension of
\[
\zeta(t)=
\begin{cases}
  t,   & 0 \le t \le \frac{1}{2}, \\[2pt]
  1-t, & \frac{1}{2} \le t \le 1.
\end{cases}
\]
For $k\ge 1$ and a unit vector $a\in\Rd$, set
\begin{equation}\label{eq:gap-laminate}
 v_k(x)=\frac{\sqrt{s}}{hk}\zeta(kx_1)a\,\,\,\Longrightarrow\,\,\,
 F_k(x)=h\nabla v_k(x)=\sqrt{s}\,\zeta'(kx_1)a\otimes e_1 .
\end{equation}
Then $|F_k|^2=s$ a.e. in $\Omega$. Hence the second term on the RHS of \eqref{eq:square} is zero, while it is not hard to check that the first term goes to zero as $k\to 0$. Taking now the limit in \eqref{eq:square} we get that
\[
\mathcal J_1(v,F)\to m_1=-\frac{1+\beta}{4}s^2<0.
\]
The latter tell us that in the first step the scheme selects $(v^1,F^1)\neq (0,0)$. Indeed, due to the second relation in Proposition \ref{prop:ekeland}, we know that
\[
\mathcal J_1(v^1,F^1)\leq m_1+h^2,
\]
whereas $J_1(v^0,F^0)=0$. Hence, for all $h^2<\frac{1}{1+\beta}$, the selection inequality gives that 
\[
\mathcal J_1(v^0,F^0)=0>\mathcal J_1(v^1,F^1).
\]
In addition, he know that
\[
\frac{1}{2}\|v^1\|_2^2+\frac{1+\beta}{4}\||F^1|^2-s\|_2^2\leq h^2,
\]
which in turn says that $v^1\to 0$ and $|F^1|^2\to s$ in $L^2$ as $h\to 0$. The total energy hence satisfies
\[
E^1=\tfrac12\|v^1\|_2^2+\int_\Omega\big(1-|F^1|^2\big)^2\dx\to (1-s)^2.
\]
From the error bound of Proposition \ref{prop:scheme} we can prove that, after $M$ time steps,
\[
E^M\leq E^1 + Th,
\]
and thus, the energy gaps produced after the fist step tend to zero as $h\to 0$. The above estimate can be preserved also for the limiting energy $E$ and hence, we infer that
\[
E_0-E(0+)\ge 1-(1-s)^2=s(2-s)>0.
\]
The latter tell us that the limiting solution loses at least $s(2-s)$ amount of energy immediately after the first step. 
\end{example}

\section{A viscous approximation}\label{sec:viscous}
In the above discussion, the penalty in \eqref{eq:penalty} is introduced to control the differences $F^j-F^{j-1}$. In general, it also has another interpretation. By the first equation in \eqref{eq:disc-eq} we see that
\[
 \alpha(F^j-F^{j-1})=\alpha h\nabla v^j,
\]
and thus the stress in our scheme contains a viscous term of
Kelvin--Voigt type, with viscosity $\alpha h$. For fixed $\alpha$
this viscosity tends to zero with $h$, although the total energy
dissipated by this term need not vanish. This observation suggests
an alternative way to obtain a solution of \eqref{eq:system}. We
first let $h\to 0$ at fixed viscosity and then let the
viscosity tend to zero.

Under the hypotheses of Theorem \ref{thm:main}, for $0<\eps\le1$ and $\beta>0$, we replace the penalty $P$ in \eqref{eq:penalty} by
\[
 P_{h,\eps}(Z)=\frac{\eps}{2h}|Z|^2+\frac{\beta}{p}|Z|^p.
\]
As in Lemma \ref{lem:averaged-coercivity}, it is not hard to check that the averaged energy is coercive. The term of order $p$ estimates the sum of $\|F^j-F^{j-1}\|_p^p$ independently of $h$
and $\eps$, while, for fixed $h$ and $\eps$, the selection in
Proposition \ref{prop:ekeland} applies with $\alpha=\eps/h$.

With this choice we have
\begin{align*}
 DP_{h,\eps}(F^j-F^{j-1})
 &=\eps\nabla v^j+\beta|F^j-F^{j-1}|^{p-2}(F^j-F^{j-1}),\\
 DP_{h,\eps}(F^j-F^{j-1}):(F^j-F^{j-1})
 &=h\eps|\nabla v^j|^2+\beta|F^j-F^{j-1}|^p.
\end{align*}
Testing the discrete momentum equation with $v^j$ and
summing as in the proof of Proposition \ref{prop:scheme}, we obtain
\begin{equation}\label{eq:viscous-bounds}
\begin{aligned}
 \max_{0\le j\le N}\big(\|v^j\|_2^2+\|F^j\|_p^p\big)+\sum_{j=1}^N\big(\|v^j-v^{j-1}\|_2^2+\beta\|F^j-F^{j-1}\|_p^p+h\eps\|\nabla v^j\|_2^2\big)\le C,
\end{aligned}
\end{equation}
where $C$ is independent of $h$ and $\eps$. In the notation of
\eqref{eq:interpolation} this gives
\begin{equation}\label{eq:viscous-velocity}
 \|F_h-F_h^-\|_{L^p(Q_T)}^p\le Ch,\qquad
 \sqrt{\eps}\|\nabla v_h\|_{L^2(Q_T)}\le C.
\end{equation}
In particular,
\[
 \|S_h-S_{\mathrm{av},h}-\eps\nabla v_h\|_{L^{p'}(Q_T)}
 =\beta\|F_h-F_h^-\|_{L^p(Q_T)}^{p-1}
 \lesssim h^{1/p'}.
\]
The proof of \eqref{eq:nodal-average} uses only the bounds on $F^j$ and $F^j-F^{j-1}$ arising from \eqref{eq:viscous-bounds}. Hence, it follows that
\begin{equation}\label{eq:viscous-stress}
 S_h-\eps\nabla v_h-DW(F_h)\to 0
 \quad\text{in }L^1(Q_T)
\end{equation}
uniformly in $\eps$ as $h\to 0$.

For fixed $\eps$, \eqref{eq:A2} and \eqref{eq:viscous-bounds}
say that $v_h$ is bounded in $L^2(0,T;H^1)$ and $S_h$ bounded in
$L^2(0,T;L^{p'})$. Thus, \eqref{eq:disc-eq} bounds $\partial_t\haz{v}_h$ in $L^2(0,T;X^*)$.

Since $v^0$ belongs only in $L^2$, we set $w_h=v^1$ on $[0,h]$ and $w_h=\haz{v}_h$ on $[h,T]$. Observe that $w_h$ is continuous at $h$ and constant on $[0,h]$, hence
\[
\begin{aligned}
 \|w_h\|_{L^2(0,T;H^1)}^2
 &\lesssim h\sum_{j=1}^N\|v^j\|_{H^1}^2\le C_\eps,\\
 \|\partial_t w_h\|_{L^2(0,T;X^*)}
 &=\|\partial_t\haz{v}_h\|_{L^2(h,T;X^*)}\le C.
\end{aligned}
\]
Then, the Aubin--Lions
lemma gives relative compactness of $(w_h)_h$ in $L^2(Q_T)$, and
by \eqref{eq:affine-comparison} we also infer that 
\[
 \|w_h-v_h\|_{L^2(Q_T)}^2
 =\frac h3\sum_{j=2}^N\|v^j-v^{j-1}\|_2^2\lesssim h.
\]
Thus, up to a subsequence,
\[
 v_h\to\ve\quad\text{in }L^2(Q_T),\qquad
 \nabla v_h\weak\nabla\ve\quad\text{in }L^2(Q_T).
\]

As in the proof of Theorem \ref{thm:main}, $Y_h\to y^\eps$ in
$C([0,T];L^2)$ and $(\partial_tY_h,\nabla Y_h)$ and
$(v_h,F_h)$ generate the same Young measure $\nu_{\eps,t,x}$. Since $v_h\to\ve$ strongly in $L^2(Q_T)$, the correspoding marginal of the measure is $\delta_{\ve(t,x)}$ and hence only the stored energy can concentrate.

Using \eqref{eq:viscous-stress} and the fundamental theorem for
Young measures, we pass to the limit in the discrete equations
and obtain
\[
 \partial_t\fe=\nabla\ve,\qquad
 \partial_t\ve
 =\dv\big(\la\nu_\eps,DW(\lambda)\ra+\eps\nabla\ve\big)
\]
with initial data \eqref{D}, where
$\fe=\nabla y^\eps=\la\nu_\eps,\lambda\ra$ and
$\ve=\partial_t y^\eps$.

Finally, let $0\le\chi\in C_c^1([0,T))$. In the summation by parts argument in Step 7 of the proof of Theorem \ref{thm:main}, we now also have the viscous term, and hence we find
\[
\begin{aligned}
 E_0\chi(0)+\int_{Q_T}\chi'(t)e(F_h,v_h)\dx\dt\ge\eps h\sum_{j=1}^N\chi(t_{j-1})\|\nabla v^j\|_2^2-Th\|\chi\|_\infty.
\end{aligned}
\]
Since $\chi_h^-\to\chi$ uniformly on $[0,T]$ we infer that
\begin{equation}\label{eq:viscous-energy}
\begin{aligned}
 E_0\chi(0)+\int_{Q_T}\chi'(t)\la\nu_{\eps,t,x},e\ra\dx\dt
+\int_{[0,T]\times\Omega}\chi'(t)\,\d\gamma_\eps(t,x)\ge\eps\int_{Q_T}\chi(t)|\nabla\ve|^2\dx\dt.
\end{aligned}
\end{equation}
By \eqref{eq:viscous-velocity} and weak lower semicontinuity we infer that
\[
 \|\eps\nabla v_h\|_{L^2(Q_T)}
 +\|\eps\nabla\ve\|_{L^2(Q_T)}\le C\sqrt{\eps}.
\]
Thus \eqref{eq:viscous-stress} now translates to
\[
S_h-DW(F_h)\to 0,
\]
in $L^1(Q_T)$ as $h,\eps\to  0$. The viscous dissipation need not tend to zero, but its sign suffices to pass to the limit in the energy inequality.

Finally, we can choose $\eps_k\to 0$ and through a diagonal argument we can take $h_k\to 0$ such that 
\[
\|Y_{h_k}-y^{\eps_k}\|_{C([0,T];L^2)}\to 0.
\]
Hence, the discrete and viscous solutions have the same  limits. If we apply this argument to the sequence $(h_k,\eps_k)\to 0$, we produce a dissipative measure-valued solution of \eqref{eq:system}.

\section{The quasiconvex case}\label{sec:qc}

In Section \ref{sec:proof-prop}, the lack of convexity of the energy $\mathcal J_j$ leads us to use Ekeland's variational principle and select approximate minimisers. This produces the additional term $R^j/h$ in the discrete momentum equation, and the term $r_j=R^j(v^j)$ in the energy balance. The control of $r_j$ allows us to prove the desired energy inequality in the limit.

Under quasiconvexity assumptions on $W$, we can minimise $\mathcal J_j$ exactly. Indeed, as we show in the proof of the Proposition below, the averaging in \eqref{eq:Psi} preserves quasiconvexity in $F$ for each fixed $A$. Then, the direct method then returns a minimiser at every time step as the penalty is convex. The satisfaction of the Euler-Lagrange equations at this minimiser forces the residual to vanish, i.e. $r_j=0$. The discrete equation
of linear momentum therefore holds exactly, and summing \eqref{eq:energy-step} gives
\[
 E^M+\sum_{j=1}^M\int_\Omega D^j\dx=E_0,
 \quad\text{for any}\quad 1\le M\le N .
\]
Hence, for any $h$, the loss of mechanical
energy comes entirely from the velocity and deformation gradient increments.

\begin{proposition}\label{prop:qc}
Assume \textup{(W\ref{W1})}--\textup{(W\ref{W3})},
and let $W$ be quasiconvex. For every $h=T/N$ and $\beta>0$, there exists a minimiser $(v^j,F^j)\in \mathcal A_j$ of $\mathcal J_j$ satisfying
\begin{align*}
 \frac{v^j-v^{j-1}}{h}&=\dv S^j\quad\text{in }X^*,\\
 E^j+\int_\Omega D^j\dx&=E^{j-1}.
\end{align*}
\end{proposition}

\begin{proof}
Fix $A,F\in\R^{d\times d}$ and define $F_s:=A+s(F-A)$ for $0<s\le1$. For $\varphi\in W^{1,\infty}_0(Q;\Rd)$, quasiconvexity of $W$ at $F_s$ tested against $s\varphi$ gives
\[
\int_Q\frac{W(F_s+s\nabla\varphi)-W(F_s)}{s}\dx\geq0.
\]
Observe that
\[
 \frac{W(F_s+s\nabla\varphi)-W(F_s)}{s}
 =\int_0^1 DW(F_s+ts\nabla\varphi):\nabla\varphi\,\d t,
\]
and since $\nabla\varphi$ is bounded,  \eqref{eq:Psi} gives
\[
 \int_\Omega\big[\Psi(F+\nabla\varphi;A)-\Psi(F;A)\big]\dx\ge0 .
\]
Hence $\Psi(\cdot\,;A)$ is quasiconvex for every $A$, and by
\eqref{eq:auxiliary} and the convexity of $P$, so is
$\widetilde W(\cdot\,;A)$.

Fix now $j$ and consider the minimisation of the energy
\[
 \mathcal J_j(v,F^{j-1}+h\nabla v)
 =\int_\Omega\left[\tfrac12|v-v^{j-1}|^2
 +\Psi(F^{j-1}+h\nabla v;F^{j-1})+P(h\nabla v)\right]\dx,
\]
over $v\in X=W^{1,p}(\Omega;\Rd)$. Let $(v_k,F_k)$ be a minimising
sequence in $\mathcal A_j$. By \eqref{eq:A5}, up to a subsequence,
\[
 v_k\weak v^j\quad\text{in }X,\qquad
 v_k\to v^j\quad\text{in }L^2 .
\]
It follows that
\[
 F_k=F^{j-1}+h\nabla v_k\weak F^{j-1}+h\nabla v^j=:F^j
 \quad\text{in }L^p,
\]
and so $(v^j,F^j)\in\mathcal A_j$.

It is not hard to check that for almost every $x\in\Omega$, the function
\[
 H\mapsto\Psi(F^{j-1}(x)+hH;F^{j-1}(x))
\]
is quasiconvex, and by \eqref{eq:averaged-coercivity} we know that
\[
 -C(1+|F^{j-1}|^p)
 \le\Psi(F^{j-1}+hH;F^{j-1})
 \le C(1+|F^{j-1}|^p+h^p|H|^p).
\]
Since $F^{j-1}\in L^p$, we may add $C(1+|F^{j-1}|^p)$ and apply
the weak lower semicontinuity theorem of Acerbi and Fusco
\cite{AF84} to obtain
\[
 \int_\Omega\Psi(F^j;F^{j-1})\dx
 \le\liminf_{k\to\infty}\int_\Omega\Psi(F_k;F^{j-1})\dx .
\]
The kinetic term converges strongly and the penalty is weakly lower semicontinuous by convexity. Hence
\[
 m_j\le\mathcal J_j(v^j,F^j)
 \le\liminf_{k\to\infty}\mathcal J_j(v_k,F_k)=m_j .
\]

Finally, for every $\phi\in X$ and $t\in\R$ the pair
$(v^j+t\phi,F^j+th\nabla\phi)$ belongs to $\mathcal A_j$.
By minimality and \eqref{eq:pair-error},
\[
 \begin{aligned}
 0=\left.\frac{\d}{\d t}
 \mathcal J_j(v^j+t\phi,F^j+th\nabla\phi)\right|_{t=0}=\int_\Omega\big[(v^j-v^{j-1})\cdot\phi+hS^j:\nabla\phi\big]\dx .
 \end{aligned}
\]
This gives the discrete momentum equations with $R^j=0$.
Setting $y^j=y^{j-1}+hv^j$ at each step, we obtain $F^j=\nabla y^j$. In addition, \eqref{eq:select} holds with $\mathcal J_j(v^j,F^j)=m_j$, and so the energy identity follows from \eqref{eq:energy-step}, since $r_j=0$.
\end{proof}

\section*{Acknowledgements and AI declaration}
The research of KK was partially supported by EPSRC, United Kingdom EP/X038998/1
grant. AV is funded in whole by the Austrian Science Fund (FWF), grant number 10.55776/ESP2735124. The manuscript was written independently by the authors, who take full responsibility for its content. ChatGPT Astra was used to improve the presentation and to check the proofs for fatal mathematical errors and logical gaps. Example \ref{ex:quartic} was entirely developed by ChatGPT while its mathematical exposition was subsequently refined by the authors. All other mathematical statements and proofs have been obtained solely by the authors.

\end{document}